\documentclass[11pt]{amsart}
\usepackage[a4paper,margin=2.4cm]{geometry}
\usepackage[utf8]{inputenc}
\usepackage[T1]{fontenc}
\usepackage{lmodern}
\usepackage{amssymb,mathtools}
\usepackage{enumitem,booktabs,array,graphicx}
\usepackage[most]{tcolorbox}
\usepackage{tikz}\usetikzlibrary{arrows.meta}
\usepackage{hyperref}
\hypersetup{colorlinks=true,linkcolor=black,urlcolor=black,citecolor=black}

\newcommand{\R}{\mathbb R}\newcommand{\Z}{\mathbb Z}\newcommand{\one}{\mathbf 1}
\newcommand{\typ}{\mathrm{typ}}\newcommand{\Sw}{\mathrm{Sw}}\newcommand{\Rev}{\mathrm{Rev}}
\newcommand{\hpa}{\hat\phi_\alpha}\newcommand{\hpb}{\hat\phi_\beta}
\newcommand{\Bc}{\mathcal B}\newcommand{\Vc}{\mathcal V}\newcommand{\Zc}{\mathcal Z}
\newcommand{\Oc}{\mathcal O}\newcommand{\Cc}{\mathcal C}\newcommand{\Hc}{\mathcal H}
\newcommand{\Lc}{\mathcal L}\newcommand{\F}{\mathcal F}\newcommand{\Mat}{\mathrm{Mat}}
\newcommand{\Ra}{R_{\alpha\beta}}\newcommand{\Sa}{\mathrm{Sw}_{\alpha\beta}}
\newcommand{\Var}{\mathrm{Var}}\newcommand{\Cov}{\mathrm{Cov}}
\newcommand{\nop}{\mathrm{op}}\newcommand{\ncl}{\mathrm{cl}}

\newtcolorbox{nota}{colback=gray!6,colframe=gray!55,left=5pt,right=5pt,top=3pt,bottom=3pt}
\theoremstyle{plain}
\newtheorem{mainthm}{Theorem}

\newtheorem{theorem}{Theorem}[section]
\newtheorem{proposition}[theorem]{Proposition}
\newtheorem{lemma}[theorem]{Lemma}
\newtheorem{corollary}[theorem]{Corollary}
\theoremstyle{definition}
\newtheorem{definition}[theorem]{Definition}
\newtheorem{example}[theorem]{Example}
\theoremstyle{remark}
\newtheorem{remark}[theorem]{Remark}
\newtheorem*{claim}{Claim}
\setlist[enumerate]{leftmargin=*,itemsep=1pt,topsep=2pt}
\setlist[itemize]{leftmargin=*,itemsep=1pt,topsep=2pt}

\begin{document}

\title{Coexistence of equilibrium states on the Dyck shift}

\author{Sebasti\'an A. Ram\'irez}
\address{Facultad de Matem\'aticas, Pontificia Universidad Cat\'olica de Chile, Santiago, Chile}
\email{sramired@uc.cl}

\author{Bruno Yemini}
\address{Instituto de Matem\'atica y Estad\'istica Rafael Laguardia, Facultad de Ingenier\'ia, Universidad de la
Rep\'ublica, Uruguay}
\email{byemini@fing.edu.uy}

\date{}

\subjclass[2020]{Primary 37D35, 37B10; Secondary 37A35, 82B26}

\begin{abstract}
Krieger showed that the Dyck shift on $M\ge2$ pairs of brackets has exactly two ergodic measures of maximal entropy. We
study the equilibrium states of non-zero potentials, in the Banach space $\Bc$ of H\"older potentials that do not see the
labels of unmatched brackets. A potential in $\Bc$ has either one or exactly two ergodic equilibrium states, and it has two
if and only if two pressures, computed on full shifts on $M+1$ symbols, coincide. The potentials with two ergodic
equilibrium states form a real-analytic hypersurface of $\Bc$, which is a global graph and is crossed by a first-order phase
transition. On an open and dense subset of this hypersurface the two equilibrium states have different entropies; in
particular they are not isomorphic, in contrast with Krieger's measures.
\end{abstract}

\maketitle

\section{Introduction}\label{sec:intro}

An \emph{equilibrium state} of a continuous potential $\Phi:Y\to\R$ on a subshift $Y$ is a shift-invariant Borel
probability measure which attains the supremum in the variational principle
\[
P_Y(\Phi)=\sup_{\mu}\Bigl\{h(\mu)+\int\Phi\,d\mu\Bigr\}.
\]
If $Y$ is a topologically mixing subshift of finite type, or more generally has the specification property, then every
H\"older potential has a unique equilibrium state \cite{Bow1,Bow2}. Uniqueness has since been proved under much weaker forms of
specification \cite{CT} and, for coded shifts, if the pressure of the potential exceeds the pressure of the subwords
of generating words \cite{Cli}, or the pressure carried by the sequences that are not concatenations of generating words \cite{KSW}. This paper is about what happens beyond these
criteria: \emph{when a transitive subshift admits H\"older potentials with several equilibrium states, how many are there,
which potentials have them, and how are the coexisting states related?} We answer these questions for a natural class of
potentials on the Dyck shift.

The Dyck shift $\Sigma_D$ is the set of bi-infinite sequences of $M\ge2$ types of brackets in which no bracket is closed by
one of another type. It is transitive and has topological entropy $\log(M+1)$. Krieger \cite{Kri} introduced it to disprove a
conjecture of Weiss: it has exactly two ergodic measures of maximal entropy, both fully supported and Bernoulli. It has since
been the standard example of a transitive subshift without intrinsic ergodicity. Meyerovitch \cite{Mey1} described its
tail-invariant measures. Takahasi and Yamamoto \cite{TY} showed that it codes the heterochaos baker maps of \cite{SaTY}, piecewise
affine maps of the square and the cube in which periodic points of different unstable dimensions coexist densely, and
transferred Krieger's two measures to them; see also \cite{STYY}. For the two measures of maximal entropy, exponential mixing
is proved in \cite{Tak1}, and their representation by periodic points in \cite{Tak2}.

All these results concern the potential $\Phi=0$. For other potentials much less is known. The uniqueness criteria above do
not apply to any H\"older potential on $\Sigma_D$ \cite[\S6]{KSW}. Meyerovitch \cite[\S6]{Mey2} proved a theorem of Lanford--Ruelle type for $M=2$ and potentials that depend only on the
zeroth symbol: every equilibrium state is a Gibbs measure. His proof describes these states explicitly, but does not
discuss their number. Closest to our setting, Takahasi \cite{Tak3} proved a large deviation
principle for the periodic points of $\Sigma_D$, in which the rate function of the Birkhoff averages of a continuous function
is the minimum of two convex functions, one for each of Krieger's measures; for H\"older functions that only distinguish
opening from closing brackets he obtained analyticity near the averages of these measures. We do not know of previous results
on the number of equilibrium states of non-zero potentials on $\Sigma_D$.

\subsection{Bilateral potentials}

Let $\Oc:=\{\alpha_1,\dots,\alpha_M\}$ (opening symbols) and $\Cc:=\{\beta_1,\dots,\beta_M\}$ (closing symbols). In the monoid
with zero generated by $\Oc\cup\Cc$ with the relations $\alpha_i\beta_i=1$ and $\alpha_i\beta_j=0$ ($i\neq j$), a word is
\emph{admissible} if its product is not $0$, and
\[
\Sigma_D:=\{x\in(\Oc\cup\Cc)^\Z:\ x_i\cdots x_j\text{ is admissible for all }i\le j\}.
\]
For instance $\alpha_1\alpha_2\beta_2\beta_1$ and $\beta_2\alpha_1$ are admissible, and $\alpha_1\beta_2$ is not. An opening
symbol of $x\in\Sigma_D$ at position $j$ and a closing symbol at position $k>j$ are \emph{matched} if the product of
$x_{j+1}\cdots x_{k-1}$ is $1$; they then carry the same label, since $x_j\cdots x_k$ is admissible. A symbol which is matched
with no other is \emph{unmatched}. In
\[
\cdots\beta_2\,\beta_2\,.\,\alpha_1\,\alpha_2\,\beta_2\,\beta_1\,\alpha_1\,\alpha_1\cdots
\]
the four symbols following the dot are matched in pairs, and all others are unmatched.

We use the metric $d(x,y):=2^{-\min\{|k|:\,x_k\neq y_k\}}$ on every subshift, and we fix a H\"older exponent $\theta\in(0,1]$.

\begin{definition}[Bilateral potentials]\label{def:bil}
Two points $x,y\in\Sigma_D$ \emph{differ only in labels of unmatched symbols} if, for every $k\in\Z$, the symbols $x_k,y_k$ are
both opening or both closing, and $x_k=y_k$ whenever $x_k$ is matched. A potential $\Phi\in C^\theta(\Sigma_D,\R)$ is
\emph{bilateral} if $\Phi(x)=\Phi(y)$ whenever $x,y\in\Sigma_D$ differ only in labels of unmatched symbols. We write $\Bc$ for
the set of bilateral potentials.
\end{definition}

The set $\Bc$ is a closed linear subspace of $C^\theta(\Sigma_D,\R)$, hence a Banach space.

\begin{example}\label{ex:bil}
Let $\Sigma_2:=\{O,C\}^\Z$, and let $\typ:\Sigma_D\to\Sigma_2$ replace every opening symbol by $O$ and every closing symbol by
$C$.
(a) For every $g\in C^\theta(\Sigma_2,\R)$, the \emph{type potential} $\Phi_g:=g\circ\typ$ is bilateral. In particular
$\one_{[O]}\in\Bc$, where $[O]$ is the set of points whose zeroth symbol is opening.
(b) $\Phi_a:=a\one[x_0x_1=\alpha_1\beta_1]$ ($a\in\R$) is bilateral: it reads a label, but only on a matched pair.
(c) $\one[x_0=\beta_1]$ is not bilateral: it takes the values $1$ and $0$ at the fixed points $\beta_1^\infty$ and
$\beta_2^\infty$, which differ only in labels of unmatched symbols.
\end{example}

Following Krieger, we compare $\Sigma_D$ with the full shifts on $M+1$ symbols
\[
\Sigma_\alpha:=\{\alpha_1,\dots,\alpha_M,\beta\}^\Z,\qquad\Sigma_\beta:=\{\alpha,\beta_1,\dots,\beta_M\}^\Z,
\]
which we call the \emph{shadows} of $\Sigma_D$. Let $\hpa:\Sigma_D\to\Sigma_\alpha$ replace every closing symbol by $\beta$, and let
$\hpb:\Sigma_D\to\Sigma_\beta$ replace every opening symbol by $\alpha$; both maps are onto. A potential
$\Phi\in C^\theta(\Sigma_D,\R)$ is bilateral if and only if it factors through both, that is, if and only if there are
$\Phi^\alpha\in C^\theta(\Sigma_\alpha,\R)$ and $\Phi^\beta\in C^\theta(\Sigma_\beta,\R)$ with
\[
\Phi=\Phi^\alpha\circ\hpa=\Phi^\beta\circ\hpb
\]
(Lemma~\ref{lem:bil}). These functions are unique, and we call them the \emph{pullbacks} of $\Phi$. For the potential $\Phi_a$
of Example~\ref{ex:bil}(b) they are $a\one[x_0x_1=\alpha_1\beta]$ and $a\one[x_0x_1=\alpha\beta_1]$. As H\"older potentials on
full shifts, $\Phi^\alpha$ and $\Phi^\beta$ have unique equilibrium states $\mu_{\Phi^\alpha}$ and $\mu_{\Phi^\beta}$. The
\emph{auxiliary pressures} of $\Phi\in\Bc$ are
\[
P_\alpha(\Phi):=P_{\Sigma_\alpha}(\Phi^\alpha),\qquad P_\beta(\Phi):=P_{\Sigma_\beta}(\Phi^\beta).
\]

The class $\Bc$ is natural for the following reason. If all the closing symbols of $x\in\Sigma_D$ are matched, then
$x$ can be recovered from $\hpa(x)$, because the two symbols of a matched pair carry the same label; in the same way $x$ can be
recovered from $\hpb(x)$ if all its opening symbols are matched. On such points any potential can be read in a shadow. The
bilateral potentials are exactly those for which the two functions obtained in this way extend to H\"older functions on
$\Sigma_\alpha$ and on $\Sigma_\beta$ (Lemma~\ref{lem:bil}(iii)). For a potential such as $\one[x_0=\beta_1]$ there is no such
extension to $\Sigma_\alpha$: the label of a closing symbol is seen there only at its partner, which may be arbitrarily far
away.

\subsection{Main results}

We write $\mathcal{M}(Y)$ for the set of shift-invariant Borel probability measures on a subshift $Y$, and $\sigma$ for the shift.

\pagebreak[2]
Our first main result states that the coexistence of two ergodic equilibrium states arises from the balance of the auxiliary
pressures.

\begin{mainthm}\label{thm:A}
Let $\Phi\in\Bc$. Then:
\begin{enumerate}[label=\textup{(\alph*)}]
\item $P_{\Sigma_D}(\Phi)=\max\{P_\alpha(\Phi),P_\beta(\Phi)\}$;
\item if $P_\alpha(\Phi)>P_\beta(\Phi)$, then $\Phi$ has a unique equilibrium state $\hat\mu_\alpha$, and
$\hat\mu_\alpha([O])>\frac12$; if $P_\alpha(\Phi)<P_\beta(\Phi)$, then $\Phi$ has a unique equilibrium state $\hat\mu_\beta$, and
$\hat\mu_\beta([O])<\frac12$;
\item if $P_\alpha(\Phi)=P_\beta(\Phi)$, then $\Phi$ has exactly two ergodic equilibrium states $\hat\mu_\alpha$ and
$\hat\mu_\beta$, with $\hat\mu_\beta([O])<\frac12<\hat\mu_\alpha([O])$, and every equilibrium state of $\Phi$ is a convex
combination of them.
\end{enumerate}
\end{mainthm}

In (b) and (c), $\hat\mu_\alpha$ is the unique measure in $\mathcal{M}(\Sigma_D)$ with
$(\hpa)_*\hat\mu_\alpha=\mu_{\Phi^\alpha}$, and $\hpa$ is an isomorphism of $(\Sigma_D,\sigma,\hat\mu_\alpha)$ onto
$(\Sigma_\alpha,\sigma,\mu_{\Phi^\alpha})$; symmetrically for $\hat\mu_\beta$, $\hpb$ and $\mu_{\Phi^\beta}$. In particular, $\Phi$
has more than one equilibrium state if and only if $P_\alpha(\Phi)=P_\beta(\Phi)$.

For $\Phi=0$ both auxiliary pressures are $\log(M+1)$, and Theorem~\ref{thm:A} is Krieger's theorem. The strict inequalities in
(b) and (c) explain why uniqueness criteria based on concatenations of balanced words do not apply to $\Bc$: an ergodic measure
carried by such concatenations gives mass $\frac12$ to $[O]$, so by Theorem~\ref{thm:A} it is never an equilibrium state of a
bilateral potential.

Our second main result concerns the locus of coexistence. It is a ``wall'', that is, a submanifold of codimension one of the
space of bilateral potentials; moreover, it is a graph.

\begin{mainthm}\label{thm:B}
Let $G\subset\Bc$ be the set of bilateral potentials with more than one equilibrium state.
\begin{enumerate}[label=\textup{(\alph*)}]
\item $G$ is a closed real-analytic submanifold of codimension one of $\Bc$.
\item For every $\Phi\in\Bc$, the line $\{\Phi+t\one_{[O]}:t\in\R\}$ meets $G$ in exactly one point. Hence, for every
closed hyperplane $\Hc\subset\Bc$ with $\Bc=\Hc\oplus\R\one_{[O]}$, there is a real-analytic function $\tau:\Hc\to\R$ with
$G=\{\Psi+\tau(\Psi)\one_{[O]}:\Psi\in\Hc\}$.
\item $\Bc\setminus G$ is open and dense in $\Bc$, and $P_{\Sigma_D}$ is real-analytic on $\Bc\setminus G$.
\item Let $\Phi\in G$, with ergodic equilibrium states $\hat\mu_\alpha,\hat\mu_\beta$ as in Theorem~\ref{thm:A}. The
function $t\mapsto P_{\Sigma_D}(\Phi+t\one_{[O]})$ has at $t=0$ the left and right derivatives
$\hat\mu_\beta([O])<\hat\mu_\alpha([O])$. For $t\neq0$ the potential $\Phi+t\one_{[O]}$ has a unique equilibrium state
$\mu_t$, and in the weak$^*$ topology $\mu_t\to\hat\mu_\alpha$ as $t\downarrow0$ and $\mu_t\to\hat\mu_\beta$ as
$t\uparrow0$.
\end{enumerate}
\end{mainthm}

Thus uniqueness holds on an open and dense subset of $\Bc$, and every bilateral potential can be brought to a first-order phase
transition by favouring opening or closing brackets. For $\Phi=0$ one has
$P_{\Sigma_D}(t\one_{[O]})=\log\max\{Me^t+1,\,e^t+M\}$ for $t\in\R$ (Example~\ref{ex:order1}).

A related picture was obtained by Coronel and Rivera-Letelier \cite{CR} for intermittent maps: in spaces of H\"older potentials of
suitable exponent, the set where the pressure is not real-analytic is a topological submanifold of codimension one, which
separates the potentials whose equilibrium state is the Dirac mass at the neutral fixed point from those whose equilibrium
state has positive entropy. This submanifold need not be real-analytic. Here both phases have positive entropy, the wall is
real-analytic, and it is exactly the set of potentials with more than one equilibrium state.
The mechanisms are also different: there the transition is due to the neutral fixed point, because of which H\"older potentials
on the interval need not be H\"older in the symbolic coding by a full shift; here the potentials are H\"older on the subshift, and
coexistence is possible because $\Sigma_D$ does not have the specification property.

The last main result states that, although both equilibrium states come from full shifts on $M+1$ symbols, generically on the
wall of coexistence they are not isomorphic.

\begin{mainthm}\label{thm:C}
For every $\Phi\in G$, the two ergodic equilibrium states $\hat\mu_\alpha,\hat\mu_\beta$ of $\Phi$ are Bernoulli, and
they are isomorphic if and only if $h(\hat\mu_\alpha)=h(\hat\mu_\beta)$. The set
\[
U:=\{\Phi\in G:\ h(\hat\mu_\alpha)\neq h(\hat\mu_\beta)\}
\]
of potentials whose two equilibrium states are not isomorphic is open and dense in $G$.
\end{mainthm}

Krieger's two measures have the same entropy and are therefore isomorphic, by Ornstein's theorem; they are moreover exchanged by
the involution of $\Sigma_D$ which reverses a sequence and replaces each bracket by its partner. By Theorem~\ref{thm:C} this is
exceptional. The complement $G\setminus U$ does not consist only of symmetric potentials: it contains potentials whose two
equilibrium states are isomorphic although the potential has no such symmetry (Proposition~\ref{prop:nosym}).

\subsection{Strategy}

Krieger's argument decomposes the ergodic measures on $\Sigma_D$ into those seen by $\Sigma_\alpha$, those seen by $\Sigma_\beta$,
and a neutral class seen by both, and reduces the case $\Phi=0$ to the uniqueness of the measure of maximal entropy of a full
shift. For $\Phi\neq0$ one must compare two different pressures and control the neutral class. The new ingredient is a duality
between the shadows (Lemma~\ref{lem:dual}): they see the same finite windows of $\Sigma_D$, counted with multiplicities whose
ratio is a power of $M$ determined by the numbers of opening and closing symbols of the window. It gives
\[
P_\beta(\Phi+s\one_{[O]})=P_\alpha\bigl(\Phi+(s-2\log M)\one_{[O]}\bigr)+\log M\qquad(\Phi\in\Bc,\ s\in\R),
\]
so that $P_\alpha(\Phi)$ and $P_\beta(\Phi)$ are two values of a single strictly convex function
(Proposition~\ref{prop:convex}). Strict convexity shows that the neutral class never contains an equilibrium state, which
gives Theorem~\ref{thm:A}, and that $P_\alpha-P_\beta$ is strictly increasing in the direction $\one_{[O]}$, which gives
Theorem~\ref{thm:B}. For Theorem~\ref{thm:C}, the difference of the two entropies is a real-analytic function on $G$, and $G$ is
connected because it is a global graph; so it suffices to find one point of $G$ at which this function does not vanish. We find it
near $\Phi=0$, by a second-order expansion of the pressure, and we also give an explicit example (Example~\ref{ex:witness}).
There is a geometric reason for the existence of such a point, although the proof does not use it. The two entropies
coincide at $\Phi\in G$ exactly when the ray from $0$ through $\Phi$ is tangent to $G$ at $\Phi$. If they coincided on all of
$G$, then $G$ would be a hyperplane, and it is not, because it is curved at $\Phi=0$ (Remark~\ref{rmk:radial} and
Proposition~\ref{prop:point}).

\subsection{Organization and conventions}

Section~\ref{sec:facts} fixes notation and collects standard facts and Krieger's decomposition. Section~\ref{sec:bil} describes
$\Bc$ through the shadows. Theorems~\ref{thm:A}, \ref{thm:B} and~\ref{thm:C} are proved in Sections~\ref{sec:main},
\ref{sec:wall} and~\ref{sec:noniso}.
Section~\ref{sec:classes} introduces two classes of bilateral potentials, used in the examples and in the proof of
Theorem~\ref{thm:C}.
Section~\ref{sec:sym} studies the potentials of $G$ whose two equilibrium states are
exchanged by a symmetry; among type potentials depending on two coordinates, all coexistence arises in this way
(Proposition~\ref{prop:order2}). The exponent $\theta$ only fixes the topology of $\Bc$ (Remark~\ref{rmk:exponent}). A general
H\"older potential on $\Sigma_D$ is not bilateral; what we do not know outside $\Bc$ is discussed in Remark~\ref{rmk:spaces}.

\section{Preliminaries}\label{sec:facts}

\subsection{Notation}\label{sec:setting}

All shifts are two-sided, with the left shift $(\sigma x)_k:=x_{k+1}$. On a subshift $Y$ we use the metric
$d(x,y):=2^{-n(x,y)}$, $n(x,y):=\min\{|k|:x_k\neq y_k\}$. For $a\le b$ we write $x_{[a,b]}:=x_a\cdots x_b$;
$\Lc_n(Y)$ is the set of words $x_{[0,n)}$ with $x\in Y$, and $[w]:=\{x\in Y:x_{[0,n)}=w\}$ for $w\in\Lc_n(Y)$. For
words $u,v,w$, $u^\infty.w\,v^\infty$ is the point whose coordinates in $[0,|w|)$ spell $w$, preceded by copies of
$u$ and followed by copies of $v$. $C^\theta(Y,\R)$ is the Banach space of $\theta$-H\"older
functions with the norm $\|\varphi\|:=\|\varphi\|_\infty+|\varphi|_\theta$, where
$|\varphi|_\theta:=\sup_{x\neq y}|\varphi(x)-\varphi(y)|/d(x,y)^\theta$. Composition with a $1$-Lipschitz map (for
instance a one-block code) does not increase $|\cdot|_\theta$. For $\mu\in \mathcal{M}(Y)$, $h(\mu)$ is the entropy;
$S_n\varphi:=\sum_{k=0}^{n-1}\varphi\circ\sigma^k$, and $\phi_*\mu:=\mu\circ\phi^{-1}$. A measure $\mu$ is \emph{carried} by a
Borel set $A$ if $\mu(A)=1$. Two functions are \emph{cohomologous}, $\varphi\sim\chi$, if $\varphi-\chi=\xi\circ\sigma-\xi$ for
some $\xi\in C(Y,\R)$; cohomologous potentials have the same pressure and the same equilibrium states.

\emph{Reduced forms.} In the monoid of the introduction every word over $\Oc\cup\Cc$ has a unique reduced form, obtained by
repeatedly cancelling adjacent factors $\alpha_i\beta_j$; it is $0$ or a word
$\beta_{j_1}\cdots\beta_{j_a}\alpha_{i_1}\cdots\alpha_{i_b}$, and the word is admissible if and only if it is not $0$.

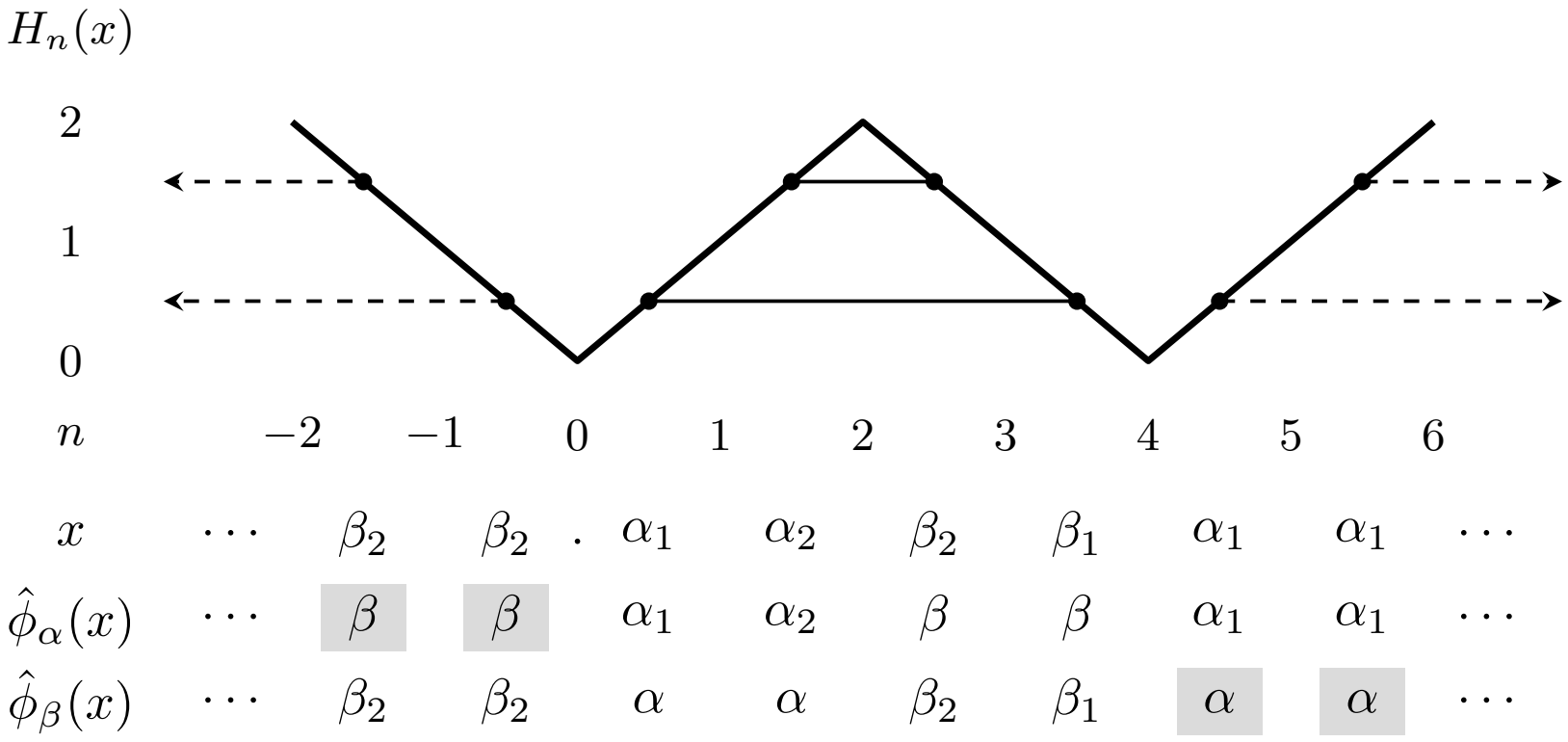
\begin{figure}[ht]\centering
\begin{tikzpicture}[x=0.98cm,y=0.82cm,>=stealth,font=\small]
\draw[line width=0.7pt] (2.5,0.5)--(5.5,0.5) (3.5,1.5)--(4.5,1.5);
\draw[line width=0.7pt,dashed,->] (0.5,1.5)--(-0.9,1.5);
\draw[line width=0.7pt,dashed,->] (1.5,0.5)--(-0.9,0.5);
\draw[line width=0.7pt,dashed,->] (6.5,0.5)--(8.9,0.5);
\draw[line width=0.7pt,dashed,->] (7.5,1.5)--(8.9,1.5);
\draw[line width=1.3pt,line join=round] (0,2)--(1,1)--(2,0)--(3,1)--(4,2)--(5,1)--(6,0)--(7,1)--(8,2);
\foreach \i/\h in {0.5/1.5,1.5/0.5,2.5/0.5,3.5/1.5,4.5/1.5,5.5/0.5,6.5/0.5,7.5/1.5} \fill (\i,\h) circle (1.7pt);
\foreach \h in {0,1,2} \node[font=\footnotesize] at (-1.55,\h) {$\h$};
\node[font=\footnotesize] at (-1.55,2.75) {$H_n(x)$};
\node[font=\footnotesize] at (-1.55,-0.62) {$n$};
\foreach \i in {0,...,8} \node[font=\footnotesize] at (\i,-0.62) {$\number\numexpr\i-2\relax$};
\foreach \i in {0.5,1.5} \fill[black!14] (\i-0.3,-2.43) rectangle (\i+0.3,-1.87);
\foreach \i in {6.5,7.5} \fill[black!14] (\i-0.3,-3.13) rectangle (\i+0.3,-2.57);
\node at (-1.55,-1.45) {$x$}; \node at (2,-1.51) {.};
\node at (-1.55,-2.15) {$\hpa(x)$};
\node at (-1.55,-2.85) {$\hpb(x)$};
\foreach \i/\a/\b/\c in {0.5/\beta_2/\beta/\beta_2,1.5/\beta_2/\beta/\beta_2,2.5/\alpha_1/\alpha_1/\alpha,3.5/\alpha_2/\alpha_2/\alpha,
  4.5/\beta_2/\beta/\beta_2,5.5/\beta_1/\beta/\beta_1,6.5/\alpha_1/\alpha_1/\alpha,7.5/\alpha_1/\alpha_1/\alpha}
  {\node at (\i,-1.45) {$\a$}; \node at (\i,-2.15) {$\b$}; \node at (\i,-2.85) {$\c$};}
\foreach \y in {-1.45,-2.15,-2.85} {\node at (-0.4,\y) {$\cdots$}; \node at (8.4,\y) {$\cdots$};}
\end{tikzpicture}
\caption{Heights of the point $x=\cdots\beta_2\,\beta_2\,.\,\alpha_1\,\alpha_2\,\beta_2\,\beta_1\,\alpha_1\,\alpha_1\cdots$ of
the introduction, and what the two shadows see of it. From the middle of its step, each opening symbol looks horizontally to the
right and each closing symbol to the left. Two symbols that see each other are matched (solid segments), and a symbol that sees no
other is unmatched (dashed arrows). The map $\hpa$ erases the labels of closing symbols, and $\hpb$ those of opening symbols; the
label of a matched symbol can be recovered from its partner, so only the labels on the grey squares are lost.}\label{fig:heights}
\end{figure}

\emph{Types and heights.} In each of the shifts $\Sigma_D$, $\Sigma_2$, $\Sigma_\alpha$, $\Sigma_\beta$, $[O]$ and $[C]$ denote the
sets of points whose zeroth symbol is opening, resp.\ closing (in $\Sigma_\alpha$ the symbol $\beta$ is closing, and in
$\Sigma_\beta$ the symbol $\alpha$ is opening), and
$c:=\one_{[O]}-\one_{[C]}$. For $n\in\Z$ the \emph{height} $H_n:\Sigma_D\to\Z$ is
\[
H_0:=0,\qquad H_n:=\sum_{k=0}^{n-1}c\circ\sigma^k,\qquad H_{-n}:=-\sum_{k=1}^{n}c\circ\sigma^{-k}\qquad(n\ge1).
\]
Thus $H_{n+1}-H_n=c\circ\sigma^n$ for all $n\in\Z$, and $\sum_{m=j}^{l}c(\sigma^mx)=H_{l+1}(x)-H_j(x)$ for $j\le l$:
the height goes up by one at each opening and down by one at each closing. For instance, if
$x_{[0,4)}=\alpha_1\alpha_2\beta_2\beta_1$, then $(H_0,\dots,H_4)(x)=(0,1,2,1,0)$.
Figure~\ref{fig:heights} shows the heights of a point that contains this word, the one displayed in the introduction.

\emph{Matching.} In terms of heights, the opening symbol of $x\in\Sigma_D$ at $j$ and the closing symbol at $k>j$ are matched if and
only if
\[
H_{k+1}(x)=H_j(x)<H_m(x)\qquad\text{for all }j<m\le k,
\]
since an admissible word has product $1$ if and only if its heights, measured from its first position, are non-negative and end at
$0$. As heights move by unit steps, a closing symbol at $k$ is matched if and only if $H_j(x)=H_{k+1}(x)$ for some $j\le k$, and its
\emph{partner} is the opening symbol at the largest such $j$; an opening symbol at $j$ is matched if and only if $H_l(x)=H_j(x)$ for
some $l>j$, and its partner is the closing symbol at $l-1$ for the least such $l$. In Figure~\ref{fig:heights},
partners are the two ends of a solid segment. In particular matching depends only on
$\typ(x)$, and two points that differ only in labels of unmatched symbols have the same matched positions. Put
\begin{gather*}
A_\alpha:=\{H_n\to+\infty,\ H_{-n}\to-\infty\},\qquad A_\beta:=\{H_n\to-\infty,\ H_{-n}\to+\infty\},\\
A_0:=\{x\in\Sigma_D:\ \forall i\in\Z\ \exists j,j'\ge1:\ H_{i+j}(x)=H_i(x)=H_{i-j'}(x)\},
\end{gather*}
where $\{H_n\to+\infty,\ H_{-n}\to-\infty\}$ is the set of $x\in\Sigma_D$ with $H_n(x)\to+\infty$ and
$H_{-n}(x)\to-\infty$ as $n\to\infty$, and similarly for $A_\beta$. These are pairwise disjoint invariant Borel sets.
Points of $A_\alpha$ have infinitely many unmatched opening symbols, points of $A_\beta$ infinitely many unmatched
closing symbols, and in points of $A_0$ every symbol is matched. For instance $(\alpha_1\beta_1)^\infty\in A_0$,
$\alpha_1^\infty\in A_\alpha$, and $\beta_1^\infty.\alpha_1^\infty$ lies in none of the three sets. By Krieger
(Proposition~\ref{prop:krieger}), every ergodic measure is carried by exactly one of them.

\emph{Shadows.} Types, heights and matching are defined on $\Sigma_\alpha$ and $\Sigma_\beta$ by the same formulas, and
$\typ_\alpha:\Sigma_\alpha\to\Sigma_2$, $\typ_\beta:\Sigma_\beta\to\Sigma_2$ are the type maps. The maps $\hpa$ and $\hpb$ are
one-block codes: $\hpa$ forgets the labels of closing symbols and $\hpb$ those of opening symbols. They are $1$-Lipschitz, commute
with $\sigma$, and preserve types, heights and matching.

\subsection{Standard facts}

Let $Y$ be a full shift and $\varphi,\chi\in C^\theta(Y,\R)$.
The pressure of $\varphi$ is the exponential growth rate of its \emph{partition functions}
$Z_n(Y,\varphi)$ \cite[Lemma~1.20, Thm~1.22]{Bow2}:
\[
Z_n(Y,\varphi):=\sum_{w\in\Lc_n(Y)}\exp\Bigl(\sup_{[w]}S_n\varphi\Bigr)\quad(n\ge1),\qquad
P_Y(\varphi)=\lim_{n\to\infty}\frac1n\log Z_n(Y,\varphi).
\]
Hence two potentials, possibly on different full shifts, have the same pressure as soon as the quotient of their $n$-th partition
functions stays between two positive constants independent of $n$. We also use the following facts.
\begin{itemize}
\item[(F1)] (Uniqueness) $\varphi$ has a unique equilibrium state $\mu_\varphi$; it is ergodic, gives positive mass to every
cylinder, and $(Y,\sigma,\mu_\varphi)$ is Bernoulli \cite[Thms~1.22, 1.25]{Bow2}, \cite{FO}, that is, isomorphic to a full shift
endowed with a product measure: it is weak Bernoulli, and weak Bernoulli systems are Bernoulli \cite{FO}. The measure
$\mu_\varphi$ itself is in general not a product measure; if $\varphi$ depends only on $x_{[0,n)}$, it is the Markov measure
of (F5).
\item[(F2)] (Derivatives of the pressure) $P_Y$ is real-analytic on $C^\theta(Y,\R)$, with $DP_Y(\varphi)(\chi)=\int\chi\,d\mu_\varphi$ and
$D^2P_Y(\varphi)(\chi,\chi)=\sigma^2_{\mu_\varphi}(\chi)$, where
$\sigma^2_{\mu}(\chi):=\lim_n\frac1n\Var_{\mu}(S_n\chi)=\sum_{j\in\Z}\Cov_{\mu}(\chi,\chi\circ\sigma^j)$ is the
asymptotic variance \cite[Ch.~4]{PP}, \cite{Rue}.
\item[(F3)] (Strict convexity) $\sigma^2_{\mu_\varphi}(\chi)=0$ if and only if $\chi$ is cohomologous to a constant; hence
$s\mapsto P_Y(\varphi+s\chi)$ is strictly convex unless $\chi\sim$ const \cite[Ch.~4]{PP}. (Liv\v sic \cite{Liv}) $\chi\sim k\in\R$
if and only if $S_p\chi(x)=pk$ whenever $\sigma^px=x$; the ``only if'' part holds on every subshift.
\item[(F4)] (Time reversal) If $J:Y\to Y'$ is a homeomorphism onto a full shift with $J\circ\sigma=\sigma^{-1}\circ J$, then
$P_Y(\varphi'\circ J)=P_{Y'}(\varphi')$ and $\mu_{\varphi'\circ J}=(J^{-1})_*\mu_{\varphi'}$ for every
$\varphi'\in C^\theta(Y',\R)$, since $\sigma$ and $\sigma^{-1}$ have the same invariant measures and entropies
\cite[Thm~4.13]{Wal}.
\item[(F5)] (Transfer matrices) If $\varphi$ depends only on $x_{[0,n)}$ with $n\ge2$, then $P_Y(\varphi)=\log\rho(A_\varphi)$, where $\rho$
is the spectral radius of the transfer matrix $A_\varphi$, indexed by $\Lc_{n-1}(Y)$, with
$A_\varphi(u,v):=e^{\varphi(u_0\cdots u_{n-2}v_{n-2})}$ if $u_{[1,n-1)}=v_{[0,n-2)}$ and $0$ otherwise; $\mu_\varphi$ is
the associated Markov measure, and $\mu_\varphi[u]=l_ur_u$ for $u\in\Lc_{n-1}(Y)$, where $l,r$ are the left and right
Perron vectors with $l\cdot r=1$. If $\varphi$ depends only on $x_0$, then $P_Y(\varphi)=\log\sum_ae^{\varphi(a)}$
\cite[Ch.~2]{PP}.
\end{itemize}
For subshifts $X,Y$ and continuous potentials:
\begin{itemize}
\item[(F6)] (Variational principle) $P_Y(\Psi)=\sup\{h(\mu)+\int\Psi\,d\mu:\mu\in \mathcal{M}(Y)\}$, and the supremum may be
taken over ergodic measures. The entropy map $\mu\mapsto h(\mu)$ is upper semicontinuous on $\mathcal{M}(Y)$, and
$|P_Y(\Psi)-P_Y(\Psi')|\le\|\Psi-\Psi'\|_\infty$. Hence equilibrium states exist; they form a face of $\mathcal{M}(Y)$ whose
extreme points are the ergodic equilibrium states; and if $\Psi_t\to\Psi$ uniformly, every weak$^*$ limit of
equilibrium states of $\Psi_t$ is an equilibrium state of $\Psi$ \cite[Thms~8.2, 9.7, 9.10, 9.13]{Wal}.
\item[(F7)] (Isomorphisms) If $X_0\subset X$, $Y_0\subset Y$ are invariant Borel sets and $\phi:X_0\to Y_0$ is a shift-commuting
Borel bijection with Borel inverse, then for every $\mu\in \mathcal{M}(X)$ with $\mu(X_0)=1$ the measure $\phi_*\mu$ is
invariant, it is ergodic if and only if $\mu$ is, $h(\phi_*\mu)=h(\mu)$, and $\phi$ is an isomorphism of
$(X,\sigma,\mu)$ onto $(Y,\sigma,\phi_*\mu)$. (Ornstein \cite{Orn}) Bernoulli systems with the same finite entropy are
isomorphic.
\item[(F8)] (Atkinson) If $\nu$ is ergodic and $\chi\in L^1(\nu)$ is integer-valued and $\int\chi\,d\nu=0$,
then $\nu$-almost every point satisfies $S_n\chi=0$ for infinitely many $n\ge1$ \cite{Ati}.
\end{itemize}

\subsection{Krieger's decomposition}

\emph{Fibres of the shadows.} The map $\hpa$ is onto: a preimage of $\zeta\in\Sigma_\alpha$ is obtained by giving every
matched closing symbol the label of its partner and every unmatched one the label $1$ (Lemma~\ref{lem:window}(b),(c)).
Two points of $\Sigma_D$ have the same image under $\hpa$ if and only if they differ only in the labels of unmatched
closing symbols, since partners carry the same label. Symmetrically, $\hpb$ is onto, and its fibres consist of points
that differ only in the labels of unmatched opening symbols.

Put
\begin{gather*}
B_\alpha:=\{x\in\Sigma_D:\ \text{every closing symbol of }x\text{ is matched}\},\\
B_\beta:=\{x\in\Sigma_D:\ \text{every opening symbol of }x\text{ is matched}\},
\end{gather*}
which are invariant Borel sets. Let $K_\alpha:=\hpa(B_\alpha)$, $\phi_\alpha:=\hpa|_{B_\alpha}:B_\alpha\to K_\alpha$ and
$\psi_\alpha:=\phi_\alpha^{-1}$, which gives every closing symbol the label of its partner; symmetrically $K_\beta$,
$\phi_\beta$, $\psi_\beta$.

The following diagrams collect the maps introduced so far. The one on the left commutes, because $\hpa$ and $\hpb$
preserve types. In the one on the right, $\phi_\alpha$ is the restriction of $\hpa$ to $B_\alpha$, where $\hpa$ is injective, and
$\psi_\alpha$ is its inverse; there is a symmetric diagram for $\beta$.
\begin{center}
\begin{tikzpicture}[>=stealth,line width=0.5pt,font=\small]
\node (D) at (0,1.5) {$\Sigma_D$}; \node (a) at (-2.6,1.5) {$\Sigma_\alpha$}; \node (b) at (2.6,1.5) {$\Sigma_\beta$};
\node (T) at (0,0) {$\Sigma_2$};
\draw[->] (D)--node[above]{$\hpa$}(a); \draw[->] (D)--node[above]{$\hpb$}(b);
\draw[->] (D)--node[right]{$\typ$}(T); \draw[->] (a)--node[below left=-2pt]{$\typ_\alpha$}(T);
\draw[->] (b)--node[below right=-2pt]{$\typ_\beta$}(T);
\begin{scope}[xshift=6.2cm]
\node (D2) at (2.8,1.5) {$\Sigma_D$}; \node (a2) at (0,1.5) {$\Sigma_\alpha$};
\node (B) at (2.8,0) {$B_\alpha$}; \node (K) at (0,0) {$K_\alpha$};
\draw[->] (D2)--node[above]{$\hpa$}(a2);
\draw[{Hooks[right,length=2pt]}->] (B)--(D2); \draw[{Hooks[right,length=2pt]}->] (K)--(a2);
\draw[->] ([yshift=2.2pt]B.west)--node[above]{$\phi_\alpha$}([yshift=2.2pt]K.east);
\draw[->] ([yshift=-2.2pt]K.east)--node[below]{$\psi_\alpha$}([yshift=-2.2pt]B.west);
\end{scope}
\end{tikzpicture}
\end{center}

A point $x\in\Sigma_D$ can be recovered from $\hpa(x)$ if all its closing symbols are matched, and from
$\hpb(x)$ if all its opening symbols are matched. The following result, due to Krieger \cite[proof of Thm.~3]{Kri}, says that
for an ergodic measure one of these two cases holds almost everywhere: the measure is carried by one of the sets
$A_\alpha$, $A_\beta$, $A_0$, each of which is contained in $B_\alpha$ or in $B_\beta$. This allows us to study ergodic
measures on $\Sigma_D$ through full shifts.

\begin{proposition}\label{prop:krieger}
\textup{(K1)} Every ergodic $\mu\in \mathcal{M}(\Sigma_D)$ gives full mass to exactly one of $A_\alpha$, $A_\beta$, $A_0$.

\textup{(K2)} $A_\alpha\cup A_0\subset B_\alpha$, $A_\beta\cup A_0\subset B_\beta$, and
$\phi_\alpha:B_\alpha\to K_\alpha$, $\phi_\beta:B_\beta\to K_\beta$ are shift-commuting Borel bijections between
invariant Borel sets, with Borel inverses $\psi_\alpha,\psi_\beta$.
\end{proposition}

Which of the three sets carries an ergodic measure $\mu$ is decided by the frequency of its opening symbols. By
Birkhoff's theorem,
$H_n/n\to2\mu([O])-1$ and $H_{-n}/n\to-(2\mu([O])-1)$ almost everywhere as $n\to\infty$. So $\mu$ is carried by $A_\alpha$ if
$\mu([O])>\frac12$, and by $A_\beta$ if $\mu([O])<\frac12$. If $\mu([O])=\frac12$, then by Atkinson's theorem (F8) the heights
return almost surely to each of their values, in the future and in the past, and $\mu$ is carried by $A_0$. This is why the value
$\frac12$ appears in Theorem~\ref{thm:A}. The same arguments are given with more detail in the proofs of Theorem~\ref{thm:A} and
Corollary~\ref{cor:A0}; compare also \cite[Lemma~3.4]{STYY}.

Proposition~\ref{prop:krieger} transports ergodic measures from $\Sigma_D$ to the shadows. The equilibrium states
of Theorem~\ref{thm:A} are obtained in the opposite direction, by lifting measures from the shadows to $\Sigma_D$. The next
lemma shows that a measure carried by $K_\alpha$ has exactly one invariant lift, and that the lift is isomorphic to it.

\begin{lemma}\label{lem:lift}
$\hpa^{-1}(K_\alpha)=B_\alpha$. Consequently, if $\nu\in \mathcal{M}(\Sigma_\alpha)$ satisfies $\nu(K_\alpha)=1$, then
$(\psi_\alpha)_*\nu$ is the unique $\mu\in \mathcal{M}(\Sigma_D)$ with $(\hpa)_*\mu=\nu$, and $\phi_\alpha$ is an isomorphism of
$(\Sigma_D,\sigma,(\psi_\alpha)_*\nu)$ onto $(\Sigma_\alpha,\sigma,\nu)$. Symmetrically on the $\beta$ side.
\end{lemma}

\begin{proof}
If $\hpa(x)=\hpa(y)$ with $y\in B_\alpha$, then $x$ and $y$ have the same types, hence the same matched positions, and
every closing symbol of $x$ is matched; so $x\in B_\alpha$. By (K2) and (F7), $\mu_0:=(\psi_\alpha)_*\nu$ is invariant,
$\phi_\alpha$ is an isomorphism of $(\Sigma_D,\sigma,\mu_0)$ onto $(\Sigma_\alpha,\sigma,\nu)$, and $(\hpa)_*\mu_0=\nu$.
If $\mu\in \mathcal{M}(\Sigma_D)$ satisfies $(\hpa)_*\mu=\nu$, then $\mu(B_\alpha)=\nu(K_\alpha)=1$, and since
$\psi_\alpha\circ\hpa=\mathrm{id}$ on $B_\alpha$, $\mu=(\psi_\alpha)_*(\hpa)_*\mu=\mu_0$.
\end{proof}

\section{Bilateral potentials}\label{sec:bil}

This section proves Lemma~\ref{lem:bil}, which describes $\Bc$ through the shadows. To compare the two shadows we record
what each of them sees of a finite window.
Both shadows see the type of every symbol. They also see the label of every pair of brackets matched inside the
window, $\Sigma_\alpha$ on the opening symbol and $\Sigma_\beta$ on the closing one, whereas the label of any other symbol
is seen by only one of them. The following definition isolates the information that is common to both shadows, which we call
visible data.

\begin{definition}\label{def:window}
Let $n\ge1$ and $t\in\{O,C\}^n$. The \emph{height} of $t$ is $h^t:\{0,\dots,n\}\to\Z$,
$h^t(m):=\sum_{i<m}c(t_i)$, where $c(O):=1$ and $c(C):=-1$. A pair $(j,k)$ with $0\le j<k<n$ is \emph{matched in $t$} if
$h^t(k+1)=h^t(j)<h^t(m)$ for all $j<m\le k$. Let $\Mat(t)$ be the set of matched pairs, and let $\nop(t)$, resp.\ $\ncl(t)$,
be the number of positions $i$ with $t_i=O$, resp.\ $t_i=C$, that lie in no matched pair. Put
\[
W_n:=\{(t,\ell):\ t\in\{O,C\}^n,\ \ell:\Mat(t)\to\{1,\dots,M\}\}.
\]
The \emph{visible data} maps $V^D_n:\Lc_n(\Sigma_D)\to W_n$, $V^\alpha_n:\Lc_n(\Sigma_\alpha)\to W_n$ and
$V^\beta_n:\Lc_n(\Sigma_\beta)\to W_n$ are $V^\ast_n(w):=(\typ(w),\ell_w)$, where $\ell_w(j,k)$ is the common label of
$w_j$ and $w_k$ if $\ast=D$ (Lemma~\ref{lem:window}(b)), the label of $w_j$ if $\ast=\alpha$, and the label of $w_k$ if
$\ast=\beta$. For a point $x$ of $\Sigma_D$, $\Sigma_\alpha$ or $\Sigma_\beta$ and integers $a\le b$, we write
$V_{[a,b]}(x):=V^\ast_{b-a+1}(x_{[a,b]})$, with $\ast$ the shift containing $x$.
\end{definition}

If $x\in\Sigma_D$ and $t=\typ(x_{[a,b]})$, then $h^t(m)=H_{a+m}(x)-H_a(x)$ for $0\le m\le b-a+1$. For instance
$t=COOC$ has $h^t=(0,-1,0,1,0)$ and $\Mat(t)=\{(2,3)\}$, so $\nop(t)=\ncl(t)=1$, and
$V_4^D(\beta_2\alpha_1\alpha_2\beta_2)=(COOC,\ (2,3)\mapsto2)$.

The next lemma collects the combinatorial facts about matched pairs that we need. Parts (a)--(c) describe how
matched pairs are placed in a word, characterize admissible words by the labels of their matched pairs, and show that
matching inside a window is consistent with matching in the whole point. Part (d) is used in Section~\ref{sec:main} to
compare pressures: it says how many words of each shadow have given visible data.
Parts (a) and (b) can be seen in Figure~\ref{fig:heights}.

\begin{lemma}\label{lem:window}
Let $t\in\{O,C\}^n$ and write $h:=h^t$.
\begin{enumerate}[label=\textup{(\alph*)}]
\item Every position lies in at most one matched pair; two matched pairs are disjoint or nested; every unmatched
position $i$ with $t_i=C$ precedes every unmatched position $i'$ with $t_{i'}=O$; and $\nop(t)-\ncl(t)=h(n)$.
\item A word $w$ over $\Oc\cup\Cc$ with $\typ(w)=t$ is admissible if and only if $w_j$ and $w_k$ carry the same label
for every $(j,k)\in\Mat(t)$; its reduced form is then spelled by its unmatched positions.
\item For $0\le p\le q<n$, the matched pairs of $t_{[p,q]}$ are the pairs of $\Mat(t)$ contained in $[p,q]$, shifted by
$-p$. For $x\in\Sigma_D$ and $a\le j<k\le b$, $(j-a,k-a)\in\Mat(\typ(x_{[a,b]}))$ if and only if the closing symbol of
$x$ at $k$ is matched with partner at $j$. Subwords of admissible words are admissible, and $\Lc_n(\Sigma_D)$ is the
set of admissible words of length $n$.
\item For $v=(t,\ell)\in W_n$, exactly $M^{\nop(t)}$ words $\gamma\in\Lc_n(\Sigma_\alpha)$ satisfy $V_n^\alpha(\gamma)=v$,
exactly $M^{\ncl(t)}$ words $\eta\in\Lc_n(\Sigma_\beta)$ satisfy $V_n^\beta(\eta)=v$, and some $w\in\Lc_n(\Sigma_D)$
satisfies $V_n^D(w)=v$. For every $x\in\Sigma_D$ and $a\le b$,
\[
V_{[a,b]}(x)=V_{[a,b]}(\hpa(x))=V_{[a,b]}(\hpb(x)).
\]
\end{enumerate}
\end{lemma}

\begin{proof}
(a) If $(j,k)\in\Mat(t)$, then $j$ is the largest $m\le k$ with $h(m)=h(k+1)$, and $k+1$ is the least $m>j$ with
$h(m)=h(j)$; so a position lies in at most one matched pair. Let $(j,k),(j',k')\in\Mat(t)$ with $j<j'\le k$. Then
$h(j')>h(j)$ and $h(m)\ge h(j')$ for $j'\le m\le k'+1$; if $k'\ge k$, this gives $h(k+1)>h(j)$, which is absurd. So
$k'<k$, and the pairs are nested. Let $t_j=O$ and $t_k=C$ with $j<k$, both unmatched. If $h(m)=h(j)$ for some $m>j$,
the least such $m$ gives $(j,m-1)\in\Mat(t)$, because $h(j+1)=h(j)+1$ and $h$ moves by unit steps; hence $h(m)>h(j)$
for all $j<m\le n$, in particular $h(k+1)>h(j)$. In the same way $h(m)>h(k+1)$ for all $m\le k$, in particular
$h(j)>h(k+1)$, a contradiction. Each matched pair contains one position of each type, so
$\nop(t)-\ncl(t)=\#\{i:t_i=O\}-\#\{i:t_i=C\}=h(n)$.

(b) A matched pair $(j,k)$ containing no other matched pair has $k=j+1$: otherwise $t_{j+1}=O$, and as
$h(k)=h(j)+1=h(j+1)$, the least $m>j+1$ with $h(m)=h(j+1)$ is at most $k$ and yields a matched pair inside $(j,k)$.
Cancelling such an adjacent factor $w_jw_{j+1}$ gives $0$ if the two labels differ; otherwise it deletes two adjacent
positions without changing the heights of the others, hence without changing the matched pairs among them. Iterating,
the reduced form of $w$ is $0$ as soon as some matched pair carries two labels, and otherwise it is the word spelled by
the unmatched positions, which has the form $\beta\cdots\beta\,\alpha\cdots\alpha$ by (a) and is not $0$.

(c) Since $h^{t_{[p,q]}}(m)=h(p+m)-h(p)$, the first statement is the definition. Next, we have
$h^{\typ(x_{[a,b]})}(m)=H_{a+m}(x)-H_a(x)$, so $(j-a,k-a)$ is matched if and only if $H_{k+1}(x)=H_j(x)<H_m(x)$
for $j<m\le k$. As $H_k=H_{k+1}+1$ and heights move by unit steps, this says that $j$ is the largest index $\le k$ with
$H_j(x)=H_{k+1}(x)$, that is, that the closing symbol at $k$ is matched with partner at $j$. If $w$ is admissible,
the matched pairs of a subword are matched pairs of $w$, so the subword is admissible by (b). Every window of
$\beta_1^\infty.w\,\alpha_1^\infty$ has the form $\beta_1^aw'\alpha_1^b$ with $w'$ a subword of $w$, and its matched
pairs are those of $w'$ (a closing symbol is matched with an opening on its left, and conversely); so this point lies
in $\Sigma_D$ by (b).

(d) Every word over the alphabet of $\Sigma_\alpha$ lies in $\Lc_n(\Sigma_\alpha)$. A word $\gamma$ with
$V^\alpha_n(\gamma)=(t,\ell)$ has type $t$, labels prescribed by $\ell$ on the openings of matched pairs, arbitrary
labels on its $\nop(t)$ unmatched openings, and all closings equal to $\beta$: there are $M^{\nop(t)}$ of them. The count on
$\Sigma_\beta$ is symmetric. The word of type $t$ with labels $\ell$ on matched pairs and label $1$ elsewhere is
admissible by (b). Finally $\hpa$ and $\hpb$ preserve types, hence matched pairs of windows; if
$(j-a,k-a)\in\Mat(\typ(x_{[a,b]}))$, then $x_j=\alpha_i$ and $x_k=\beta_i$ for a single $i$ by (b), and
$\hpa(x)_j=\alpha_i$, $\hpb(x)_k=\beta_i$.
\end{proof}

The following lemma is a characterization of bilateral potentials as the pullback of related potentials defined on both \(\Sigma_\alpha\) and \(\Sigma_\beta\).
It turns questions about $\Phi$ into questions about two H\"older potentials on full shifts, to which the facts of
Section~\ref{sec:facts} apply. The lemma also contains two estimates: by (a), $\Phi$ takes almost the same value at two
points with the same visible data in a large window around the origin, and by (b), the pullbacks depend continuously on
$\Phi$.

\begin{lemma}\label{lem:bil}
For $\Phi\in C(\Sigma_D,\R)$ the following are equivalent:
\begin{enumerate}[label=\textup{(\roman*)}]
\item $\Phi\in\Bc$;
\item there are $\Phi^\alpha\in C^\theta(\Sigma_\alpha,\R)$ and $\Phi^\beta\in C^\theta(\Sigma_\beta,\R)$ with
$\Phi=\Phi^\alpha\circ\hpa=\Phi^\beta\circ\hpb$ on $\Sigma_D$;
\item there are $\Phi^\alpha\in C^\theta(\Sigma_\alpha,\R)$ and $\Phi^\beta\in C^\theta(\Sigma_\beta,\R)$ with
$\Phi=\Phi^\alpha\circ\phi_\alpha$ on $B_\alpha$ and $\Phi=\Phi^\beta\circ\phi_\beta$ on $B_\beta$.
\end{enumerate}
In that case the functions $\Phi^\alpha,\Phi^\beta$ in \textup{(ii)} and \textup{(iii)} are unique,
and:
\begin{enumerate}[label=\textup{(\alph*)}]
\item $|\Phi(x)-\Phi(y)|\le2|\Phi|_\theta2^{-\theta(r+1)}$ whenever $x,y\in\Sigma_D$, $r\ge0$ and
$V_{[-r,r]}(x)=V_{[-r,r]}(y)$;
\item $\|\Phi^\alpha\|_\infty=\|\Phi\|_\infty$ and $|\Phi|_\theta\le|\Phi^\alpha|_\theta\le2|\Phi|_\theta$, and likewise
for $\Phi^\beta$.
\end{enumerate}
Consequently $\Bc$ is a closed linear subspace of $C^\theta(\Sigma_D,\R)$, and $\Phi\mapsto\Phi^\alpha$,
$\Phi\mapsto\Phi^\beta$ are bounded linear operators of norm at most $2$.
\end{lemma}

\begin{proof}
(ii)$\Rightarrow$(iii) is clear, since $\phi_\alpha=\hpa|_{B_\alpha}$ and $\phi_\beta=\hpb|_{B_\beta}$.

(iii)$\Rightarrow$(ii). $B_\alpha$ is dense in $\Sigma_D$: given $x$ and $r\ge0$, let
$\beta_{j_1}\cdots\beta_{j_a}\alpha_{i_1}\cdots\alpha_{i_b}$ be the reduced form of $x_{[-r,r]}$; the point that
agrees with $x$ on $[-r,r]$, carries $\alpha_{j_a}\cdots\alpha_{j_1}$ on $[-r-a,-r-1]$ and $\alpha_1$ elsewhere lies in
$\Sigma_D$, all its closing symbols are matched, and it is $2^{-(r+1)}$-close to $x$. The continuous functions $\Phi$ and
$\Phi^\alpha\circ\hpa$ agree on $B_\alpha$, hence on $\Sigma_D$. Symmetrically $\Phi=\Phi^\beta\circ\hpb$. In particular
every pair $\Phi^\alpha,\Phi^\beta$ as in (iii) is as in (ii); and the functions in (ii) are unique, because $\hpa$ and
$\hpb$ are onto.

(ii)$\Rightarrow$(i). Since $\hpa$ is $1$-Lipschitz, $\Phi\in C^\theta(\Sigma_D,\R)$ and
$|\Phi|_\theta\le|\Phi^\alpha|_\theta$. The function $\Phi$ is constant on the fibres of $\hpa$, that is, under changes of
the labels of unmatched closing symbols (Section~\ref{sec:facts}), and symmetrically under changes of the labels of unmatched
opening symbols. If $x,y$ differ only in labels of unmatched symbols, let $w$ be $x$ with the labels of its unmatched
closing symbols replaced by those of $y$. Then $w\in\Sigma_D$ by Lemma~\ref{lem:window}(b),(c), $\hpa(w)=\hpa(x)$ and
$\hpb(w)=\hpb(y)$, so $\Phi(x)=\Phi(w)=\Phi(y)$.

(i)$\Rightarrow$(a). Let $x^\flat$ agree with $x$ on $[-r,r]$ and equal $\beta_1$ to the left and $\alpha_1$ to the
right of this window, and define $y^\flat$ likewise. These points lie in $\Sigma_D$ (Lemma~\ref{lem:window}(c)), and
$d(x,x^\flat),d(y,y^\flat)\le2^{-(r+1)}$. No symbol outside the window is matched, so by Lemma~\ref{lem:window}(c) the
matched pairs of $x^\flat$ and $y^\flat$ are the pairs matched inside the window. Since
$V_{[-r,r]}(x)=V_{[-r,r]}(y)$, the points $x^\flat,y^\flat$ have the same types and the same labels on matched pairs;
they differ only in labels of unmatched symbols, and $\Phi(x^\flat)=\Phi(y^\flat)$. The H\"older bound gives (a).

(i)$\Rightarrow$(ii), (b). Since $\Phi$ is constant on the fibres of the continuous surjection $\hpa$ of compact metric
spaces, $\Phi=\Phi_0\circ\hpa$ for a unique $\Phi_0\in C(\Sigma_\alpha,\R)$, and $\|\Phi_0\|_\infty=\|\Phi\|_\infty$. Let
$\zeta,\zeta'\in\Sigma_\alpha$ agree on $[-r,r]$, and choose $x\in\hpa^{-1}(\zeta)$, $x'\in\hpa^{-1}(\zeta')$. On
$[-r,r]$ the points $x,x'$ have the same types and the same opening labels, hence the same visible data
(Lemma~\ref{lem:window}(b),(c)), and (a) gives $|\Phi_0(\zeta)-\Phi_0(\zeta')|\le2|\Phi|_\theta2^{-\theta(r+1)}$. If
$\zeta_0\neq\zeta'_0$, then $|\Phi_0(\zeta)-\Phi_0(\zeta')|\le\sup\Phi-\inf\Phi\le|\Phi|_\theta$. Hence $\Phi_0$ is
H\"older with $|\Phi_0|_\theta\le2|\Phi|_\theta$, and $\Phi^\alpha:=\Phi_0$ satisfies (ii). The $\beta$ side is
symmetric, and the lower bound in (b) was shown in (ii)$\Rightarrow$(i).

Finally, the condition in Definition~\ref{def:bil} is linear and preserved under limits in $C^\theta(\Sigma_D,\R)$, so
$\Bc$ is a closed linear subspace, and (b) gives $\|\Phi^\alpha\|\le2\|\Phi\|$.
\end{proof}

We explain here in which sense our results do not depend on the H\"older exponent $\theta$, which was fixed in the
introduction.

\begin{remark}\label{rmk:exponent}
By Lemma~\ref{lem:bil}(b), the pullbacks of $\Phi$ have the same H\"older exponent as $\Phi$. All quantities in
Theorems~\ref{thm:A}--\ref{thm:C} ($P_\alpha$, $P_\beta$, the equilibrium states and their entropies) are intrinsic to
$\Phi$; $\theta$ only fixes the topology of $\Bc=\Bc_\theta$. For $\theta<\theta'$ the inclusion
$\Bc_{\theta'}\subset\Bc_\theta$ is continuous, and the sets $G$ and $U$ of Theorems~\ref{thm:B} and~\ref{thm:C} satisfy
$G_{\theta'}=G_\theta\cap\Bc_{\theta'}$ and $U_{\theta'}=U_\theta\cap\Bc_{\theta'}$.
\end{remark}

\section{Proof of Theorem~\ref{thm:A}}\label{sec:main}

The main idea is already visible in the simplest example. If $\Phi=t\one_{[O]}$, then the pullbacks depend on one
coordinate only, and (F5) gives $P_\alpha(\Phi)=\log(Me^t+1)$ and $P_\beta(\Phi)=\log(e^t+M)$. Since
\[
\log(e^t+M)=\log\bigl(Me^{t-2\log M}+1\bigr)+\log M,
\]
the second pressure, as a function of $t$, is a translate of the first one. Lemma~\ref{lem:dual} extends this identity to all
bilateral potentials, and Proposition~\ref{prop:convex} draws from it the inequalities used to prove Theorem~\ref{thm:A}. We
return to this example in Example~\ref{ex:order1}.

For $\Phi\in\Bc$ put
\[
\delta_\alpha(\Phi):=\mu_{\Phi^\alpha}([O]),\qquad\delta_\beta(\Phi):=\mu_{\Phi^\beta}([C]),
\]
the frequency of opening symbols under $\mu_{\Phi^\alpha}$ and of closing symbols under $\mu_{\Phi^\beta}$. Whenever
$\mu_{\Phi^\alpha}(K_\alpha)=1$ we write $\hat\mu_\alpha:=(\psi_\alpha)_*\mu_{\Phi^\alpha}\in \mathcal{M}(\Sigma_D)$, which by
Lemma~\ref{lem:lift} is the unique invariant lift of $\mu_{\Phi^\alpha}$ under $\hpa$; symmetrically $\hat\mu_\beta$.
Since $\psi_\alpha$ and $\psi_\beta$ preserve types, $\hat\mu_\alpha([O])=\delta_\alpha(\Phi)$ and
$\hat\mu_\beta([O])=1-\delta_\beta(\Phi)$.

The two shadows count the same visible data with different multiplicities, $M^{\nop(t)}$ and $M^{\ncl(t)}$. Since
$\nop(t)-\ncl(t)$ is the height increment of the window, the weight $Lc$, with $L:=\log M$, converts one count into the other.
The result is the duality between the shadows announced in the introduction. In words, the pressure of $\Phi^\beta$
along the direction $\one_{[O]}$ is a translate of the pressure of $\Phi^\alpha$ along the same direction, so that
$P_\alpha(\Phi)$ and $P_\beta(\Phi)$ can be compared on the single shift $\Sigma_\alpha$.

\begin{lemma}\label{lem:dual}
For every $\Phi\in\Bc$ and $s\in\R$,
\[
P_{\Sigma_\beta}\bigl(\Phi^\beta+s\one_{[O]}\bigr)=P_{\Sigma_\alpha}\bigl(\Phi^\alpha+(s-2L)\one_{[O]}\bigr)+L,
\qquad\mu_{\Phi^\beta}([O])=\mu_{\Phi^\alpha-2L\one_{[O]}}([O]).
\]
\end{lemma}

\begin{proof}
We show that
\begin{equation}\label{eq:D0}
P_{\Sigma_\alpha}(\Psi^\alpha)=P_{\Sigma_\beta}(\Psi^\beta+Lc)\qquad\text{for every }\Psi\in\Bc.
\end{equation}
Since $\hpa,\hpb$ preserve types, $\Psi:=\Phi+s\one_{[O]}-Lc$ is bilateral with pullbacks $\Phi^\alpha+s\one_{[O]}-Lc$
and $\Phi^\beta+s\one_{[O]}-Lc$; as $c=2\one_{[O]}-1$, \eqref{eq:D0} for this $\Psi$ is the identity for pressures. The
identity for measures follows by differentiating in $s$ at $s=0$ (F2).

To prove \eqref{eq:D0} we compare the partition functions of the two shadows. We group the words of each shadow by their
visible data. Within a group the Birkhoff sums vary by a bounded amount, and Lemma~\ref{lem:window}(d) gives the size of the
group.

Fix $n\ge1$. Let $u,u'\in\Sigma_D$ satisfy $V_{[0,n-1]}(u)=V_{[0,n-1]}(u')$, and put $r_i:=\min\{i,n-1-i\}$ for $0\le
i<n$. By Lemma~\ref{lem:window}(c), $V_{[-r_i,r_i]}(\sigma^iu)=V_{[-r_i,r_i]}(\sigma^iu')$, and Lemma~\ref{lem:bil}(a)
gives
\begin{equation}\label{eq:C}
|S_n\Psi(u)-S_n\Psi(u')|\le\sum_{i<n}2|\Psi|_\theta2^{-\theta(r_i+1)}\le C:=\frac{4|\Psi|_\theta}{2^\theta-1},
\end{equation}
since each value of $r_i$ occurs at most twice. For $v\in W_n$ choose $u_v\in\Sigma_D$ with $V_{[0,n-1]}(u_v)=v$
(Lemma~\ref{lem:window}(d)) and put $a_v:=S_n\Psi(u_v)$. Let $\gamma\in\Lc_n(\Sigma_\alpha)$ with
$V_n^\alpha(\gamma)=v$, let $\zeta\in[\gamma]$ and $u\in\hpa^{-1}(\zeta)$. Then $V_{[0,n-1]}(u)=v$ by
Lemma~\ref{lem:window}(d), and $S_n\Psi^\alpha(\zeta)=S_n\Psi(u)$, because $\Psi=\Psi^\alpha\circ\hpa$ and $\hpa$ commutes
with $\sigma$. By \eqref{eq:C}, $|S_n\Psi^\alpha-a_v|\le C$ on $[\gamma]$; there are $M^{\nop(t)}$ such $\gamma$ for
$v=(t,\ell)$, so
\[
e^{-C}\sum_{v=(t,\ell)\in W_n}M^{\nop(t)}e^{a_v}\le Z_n(\Sigma_\alpha,\Psi^\alpha)\le e^{C}\sum_{v=(t,\ell)\in
W_n}M^{\nop(t)}e^{a_v}.
\]
In the same way $|S_n\Psi^\beta-a_v|\le C$ on every cylinder $[\eta]$ of $\Sigma_\beta$ with $V^\beta_n(\eta)=v$. On it
$S_nc=\nop(t)-\ncl(t)$ by Lemma~\ref{lem:window}(a), so $S_n(\Psi^\beta+Lc)$ lies within $C$ of $a_v+L(\nop(t)-\ncl(t))$; there are
$M^{\ncl(t)}$ such $\eta$, and $M^{\ncl(t)}M^{\nop(t)-\ncl(t)}=M^{\nop(t)}$. So $Z_n(\Sigma_\beta,\Psi^\beta+Lc)$ satisfies the same
bounds, the two partition functions differ at most by the factor $e^{2C}$ for every $n$, and \eqref{eq:D0} follows.
\end{proof}

By the duality, $P_\alpha(\Phi)$ and $P_\beta(\Phi)$ are the values at two points of a single function $p_\Phi$ of
one real variable, whose slopes at these points give the frequencies $\delta_\alpha(\Phi)$ and $\delta_\beta(\Phi)$. The
following proposition shows that $p_\Phi$ is strictly convex and deduces three inequalities. By the first one, the frequency
on the side of the larger auxiliary pressure is strictly greater than $\frac12$, and both frequencies are if the two pressures
coincide; in the proof of Theorem~\ref{thm:A}, this is what excludes the neutral class $A_0$ on the wall.

\begin{proposition}\label{prop:convex}
For $\Phi\in\Bc$ let $q_\Phi(s):=P_{\Sigma_\alpha}(\Phi^\alpha+s\one_{[O]})$ and $p_\Phi(s):=q_\Phi(s)-\frac s2$
($s\in\R$). Then $p_\Phi$ is real-analytic and strictly convex, it attains its minimum at a unique point, and
\[
P_\alpha(\Phi)=p_\Phi(0),\quad P_\beta(\Phi)=p_\Phi(-2L),\quad
\delta_\alpha(\Phi)=\tfrac12+p_\Phi'(0),\quad\delta_\beta(\Phi)=\tfrac12-p_\Phi'(-2L).
\]
Consequently:
\begin{enumerate}[label=\textup{(\roman*)}]
\item if $P_\alpha(\Phi)\ge P_\beta(\Phi)$ then $\delta_\alpha(\Phi)>\frac12$, and if $P_\alpha(\Phi)\le P_\beta(\Phi)$
then $\delta_\beta(\Phi)>\frac12$;
\item $\delta_\alpha(\Phi)+\delta_\beta(\Phi)>1$;
\item $\min p_\Phi<\max\{P_\alpha(\Phi),P_\beta(\Phi)\}$ and $|P_\alpha(\Phi)-P_\beta(\Phi)|<L$.
\end{enumerate}
\end{proposition}

\begin{proof}
Write $q:=q_\Phi$, $p:=p_\Phi$. By the formula for the derivative (F2), $q$ is real-analytic with $q'(s)=\mu_{\Phi^\alpha+s\one_{[O]}}([O])$, and
$0<q'<1$ by (F1), because this measure gives positive mass to every cylinder. The function $\one_{[O]}$ is not cohomologous to a constant on $\Sigma_\alpha$, since its averages at
the fixed points $\alpha_1^\infty$ and $\beta^\infty$ are $1$ and $0$; so $q$ and $p$ are strictly convex (F3). The
variational principle at these fixed points gives $q(s)\ge\Phi^\alpha(\alpha_1^\infty)+s$ and
$q(s)\ge\Phi^\alpha(\beta^\infty)$, so $p(s)\to+\infty$ as $s\to\pm\infty$, and $p$ has a unique minimiser. Clearly
$p(0)=P_\alpha(\Phi)$ and $p'(0)=\delta_\alpha(\Phi)-\frac12$. Lemma~\ref{lem:dual} with $s=0$ gives
$P_\beta(\Phi)=q(-2L)+L=p(-2L)$ and $1-\delta_\beta(\Phi)=\mu_{\Phi^\beta}([O])=q'(-2L)$, that is,
$p'(-2L)=\frac12-\delta_\beta(\Phi)$.

(i) If $p(0)\ge p(-2L)$, the mean value theorem gives $\xi\in(-2L,0)$ with $p'(\xi)\ge0$, and $p'(0)>p'(\xi)$ since
$p'$ is strictly increasing; so $\delta_\alpha>\frac12$. If $p(0)\le p(-2L)$, the same argument gives $p'(-2L)<0$, that
is, $\delta_\beta>\frac12$. (ii) $\delta_\alpha+\delta_\beta-1=p'(0)-p'(-2L)>0$. (iii) If $P_\alpha\ge P_\beta$, then
$p'(0)>0$ by (i), so $p(s)<p(0)$ for small $s<0$; symmetrically if $P_\alpha\le P_\beta$. Finally $|p'|<\frac12$, so
$|P_\alpha-P_\beta|=\bigl|\int_{-2L}^0p'(s)\,ds\bigr|<L$.
\end{proof}

\begin{proof}[Proof of Theorem~\ref{thm:A}]
Write $P:=P_{\Sigma_D}(\Phi)$ and $\F(\mu):=h(\mu)+\int\Phi\,d\mu$ for $\mu\in \mathcal{M}(\Sigma_D)$. By Lemma~\ref{lem:bil},
$\Phi=\Phi^\alpha\circ\hpa=\Phi^\beta\circ\hpb$ on $\Sigma_D$.

\emph{Step 1: $P=\max\{P_\alpha,P_\beta\}$.} Let $\mu$ be ergodic. If $\mu(A_\alpha\cup A_0)=1$, then $\mu(B_\alpha)=1$
by (K2). With $\nu:=(\phi_\alpha)_*\mu$, (K2) and (F7) give $h(\mu)=h(\nu)$, because $\phi_\alpha$ is an isomorphism, and $\int\Phi\,d\mu=\int\Phi^\alpha d\nu$;
hence $\F(\mu)\le P_\alpha$ by the variational principle (F6) on $\Sigma_\alpha$. If $\mu(A_\beta\cup A_0)=1$, then likewise $\F(\mu)\le P_\beta$. By
(K1) (one of these two cases holds) and (F6) (ergodic measures suffice), $P\le\max\{P_\alpha,P_\beta\}$. Conversely, let $\nu\in \mathcal{M}(\Sigma_\alpha)$. As $\hpa$ is a factor map, $\nu=(\hpa)_*\mu$ for some $\mu\in \mathcal{M}(\Sigma_D)$ with $h(\mu)\ge h(\nu)$, and
$\int\Phi\,d\mu=\int\Phi^\alpha d\nu$. Hence $P\ge\F(\mu)\ge h(\nu)+\int\Phi^\alpha d\nu$, and $P\ge P_\alpha$ by (F6).
Symmetrically $P\ge P_\beta$. This proves (a).

\emph{Step 2: identification.} Let $\mu$ be an ergodic equilibrium state. By (K1) and (K2), $\mu(B_\alpha)=1$ or
$\mu(B_\beta)=1$. If $\mu(B_\alpha)=1$, then with $\nu:=(\phi_\alpha)_*\mu$, Step~1 gives
\[
P=\F(\mu)=h(\nu)+\int\Phi^\alpha d\nu\le P_\alpha\le P.
\]
Hence $P_\alpha=P$, and $\nu$ is an equilibrium state of $\Phi^\alpha$, so $\nu=\mu_{\Phi^\alpha}$ by uniqueness (F1); thus
$\mu_{\Phi^\alpha}(K_\alpha)=1$ and $\mu=\hat\mu_\alpha$ by (K2), since $\psi_\alpha$ is the inverse of $\phi_\alpha$. Symmetrically, $\mu(B_\beta)=1$ forces $P_\beta=P$,
$\mu_{\Phi^\beta}(K_\beta)=1$ and $\mu=\hat\mu_\beta$.

\emph{Step 3: off the wall.} Let $P_\alpha>P_\beta$, so $P=P_\alpha$. By (F6), $\Phi$ has an ergodic equilibrium state
$\mu$. By Step~2, $\mu(B_\beta)<1$, since $\mu(B_\beta)=1$ would force $P_\beta=P$. As $A_\beta\cup A_0\subset B_\beta$,
$\mu$ is carried neither by $A_\beta$ nor by $A_0$, and (K1) gives $\mu(A_\alpha)=1$, hence $\mu(B_\alpha)=1$, and Step~2 gives $\mu_{\Phi^\alpha}(K_\alpha)=1$ and
$\mu=\hat\mu_\alpha$. Thus $\hat\mu_\alpha$ is the only ergodic equilibrium state, it is carried by $A_\alpha$, and by
(F6) it is the only equilibrium state, because the extreme points of the set of equilibrium states are ergodic; and $\hat\mu_\alpha([O])=\delta_\alpha(\Phi)>\frac12$ by
Proposition~\ref{prop:convex}(i). The case $P_\alpha<P_\beta$ is symmetric, with
$\hat\mu_\beta([O])=1-\delta_\beta(\Phi)<\frac12$. This proves (b).

\emph{Step 4: on the wall.} Let $P_\alpha=P_\beta=P$. By Proposition~\ref{prop:convex}(i), $\delta_\alpha>\frac12$ and
$\delta_\beta>\frac12$.

\begin{claim}
If $\delta_\alpha(\Phi)>\frac12$, then $\mu_{\Phi^\alpha}(K_\alpha)=1$, and $\hat\mu_\alpha$ is ergodic, carried by
$A_\alpha$, and satisfies $\F(\hat\mu_\alpha)=P_\alpha$. Symmetrically on the $\beta$ side.
\end{claim}

\emph{Proof of the claim.} Put $\nu:=\mu_{\Phi^\alpha}$; it is ergodic (F1), and $\int c\,d\nu=2\delta_\alpha-1>0$. On
$\Sigma_\alpha$ the heights are the same sums of $c$ as on $\Sigma_D$, so by Birkhoff's theorem, for $\nu$-almost every $\zeta$,
\[
\frac{H_n(\zeta)}n\to2\delta_\alpha-1>0,\qquad\frac{H_{-n}(\zeta)}n\to-(2\delta_\alpha-1)\qquad(n\to\infty),
\]
so $H_n(\zeta)\to+\infty$ and $H_{-n}(\zeta)\to-\infty$. Take $y\in\Sigma_D$ with $\hpa(y)=\zeta$. Since $\hpa$ preserves
heights, $y\in A_\alpha\subset B_\alpha$ by (K2); hence $\zeta=\phi_\alpha(y)\in K_\alpha$ and $\psi_\alpha(\zeta)=y\in
A_\alpha$. Thus $\nu(K_\alpha)=1$ and $\hat\mu_\alpha(A_\alpha)=1$. By (K2) and (F7), $\hat\mu_\alpha$ is ergodic with
$h(\hat\mu_\alpha)=h(\nu)$, and $\int\Phi\,d\hat\mu_\alpha=\int\Phi^\alpha d\nu$; so
$\F(\hat\mu_\alpha)=P_\alpha$.\hfill$\diamond$

By the claim, $\hat\mu_\alpha$ and $\hat\mu_\beta$ are ergodic equilibrium states carried by $A_\alpha$ and $A_\beta$;
they are distinct because $A_\alpha\cap A_\beta=\varnothing$. By Step~2, every ergodic equilibrium state is one of
them, and by (F6) the equilibrium states are their convex combinations. Moreover
$\hat\mu_\alpha([O])=\delta_\alpha>\frac12$ and $\hat\mu_\beta([O])=1-\delta_\beta<\frac12$. This proves (c), and the criterion for
coexistence stated after the theorem follows from (b) and (c).

\emph{Step 5: lifts.} By Steps~3 and~4, in (b) and (c) the equilibrium state carried by $A_\alpha$ is
$\hat\mu_\alpha=(\psi_\alpha)_*\mu_{\Phi^\alpha}$, with $\mu_{\Phi^\alpha}(K_\alpha)=1$. By Lemma~\ref{lem:lift} it is the
unique $\mu\in \mathcal{M}(\Sigma_D)$ with $(\hpa)_*\mu=\mu_{\Phi^\alpha}$, and $\phi_\alpha=\hpa|_{B_\alpha}$ is an isomorphism of
$(\Sigma_D,\sigma,\hat\mu_\alpha)$ onto $(\Sigma_\alpha,\sigma,\mu_{\Phi^\alpha})$. The $\beta$ side is symmetric.
\end{proof}

For later use we record what Steps~3 and~4 give: for $\Phi\in\Bc$,
\begin{equation}\label{eq:ident}
\begin{gathered}
P_\alpha(\Phi)\ge P_\beta(\Phi)\ \Longrightarrow\ \mu_{\Phi^\alpha}(K_\alpha)=1,\ \text{and}\
\hat\mu_\alpha=(\psi_\alpha)_*\mu_{\Phi^\alpha}\\
\text{is an equilibrium state of }\Phi\text{ carried by }A_\alpha,
\end{gathered}
\end{equation}
and symmetrically on the $\beta$ side.

We comment on the role of Proposition~\ref{prop:convex} in the proof of Theorem~\ref{thm:A}.

\begin{remark}\label{rmk:steps}
Except for the values of $\hat\mu_\alpha([O])$ and $\hat\mu_\beta([O])$, Steps 1--3 use only Krieger's decomposition and
Lemma~\ref{lem:bil}. For the count of equilibrium states, Proposition~\ref{prop:convex} enters only in Step~4, through the strict inequalities $\delta_\alpha,\delta_\beta>\frac12$; without them $\hat\mu_\alpha$ could be
carried by $A_0\subset B_\beta$, where Step~2 would identify it with $\hat\mu_\beta$. The next corollary quantifies
how far $A_0$ is from competing.
\end{remark}

An ergodic measure $\mu$ carried by $A_0$ is seen by both shadows and gives mass $\frac12$ to $[O]$, so by
Theorem~\ref{thm:A} it is never an equilibrium state of a potential in $\Bc$. The supremum of the free energies
$h(\mu)+\int\Phi\,d\mu$ of these measures turns out to be the minimum of the function $p_\Phi$ of
Proposition~\ref{prop:convex}, whereas $P_{\Sigma_D}(\Phi)$ is the larger of the values of $p_\Phi$ at $0$ and $-2L$.

\begin{corollary}\label{cor:A0}
For $\Phi\in\Bc$ let $P_{A_0}(\Phi):=\sup\{h(\mu)+\int\Phi\,d\mu:\ \mu\in \mathcal{M}(\Sigma_D)\text{ ergodic},\ \mu(A_0)=1\}$.
Then
\[
P_{A_0}(\Phi)=\min_{s\in\R}p_\Phi(s)<P_{\Sigma_D}(\Phi),
\]
and the supremum is attained by exactly one ergodic measure.
\end{corollary}

\begin{proof}
Let $\mu$ be ergodic with $\mu(A_0)=1$. Then $\mu([O])=\frac12$: if $d:=2\mu([O])-1>0$, then $H_n\to+\infty$ almost
everywhere, so the path $(H_n)_{n\ge0}$ attains its minimum at a last time $i$, and $H_{i+j}>H_i$ for all
$j\ge1$, contrary to the definition of $A_0$; the case $d<0$ is symmetric. By (K2), $\mu(B_\alpha)=1$, and
$\nu:=(\phi_\alpha)_*\mu$ satisfies $\nu([O])=\frac12$ and $h(\mu)+\int\Phi\,d\mu=h(\nu)+\int\Phi^\alpha d\nu$ (F7).
For every $s$, the variational principle (F6) gives
\[
h(\nu)+\int\Phi^\alpha d\nu=h(\nu)+\int(\Phi^\alpha+s\one_{[O]})\,d\nu-\frac s2\le p_\Phi(s).
\]
So $P_{A_0}(\Phi)\le\min p_\Phi$. Conversely, let $s_*$ be the minimiser of $p_\Phi$ and
$\nu_*:=\mu_{\Phi^\alpha+s_*\one_{[O]}}$; then $\nu_*([O])=q_\Phi'(s_*)=\frac12$. By Atkinson's theorem (F8) for $\sigma$ and for $\sigma^{-1}$,
$\nu_*$-almost every $\omega$ satisfies $\sum_{k=0}^{n-1}c(\sigma^k\omega)=0$ for infinitely many $n\ge1$ and
$\sum_{k=1}^{n}c(\sigma^{-k}\omega)=0$ for infinitely many $n\ge1$. Applying this to $\omega=\sigma^i\zeta$ for all
$i\in\Z$, for $\nu_*$-almost every $\zeta$ the height returns to each of its values $H_i(\zeta)$ in the future and in
the past. As in the claim in the proof of Theorem~\ref{thm:A}, a preimage $y$ of $\zeta$ under $\hpa$ lies in
$A_0\subset B_\alpha$, so $\nu_*(K_\alpha)=1$ and $(\psi_\alpha)_*\nu_*$ is an ergodic measure carried by $A_0$, with
free energy $h(\nu_*)+\int\Phi^\alpha d\nu_*=q_\Phi(s_*)-\frac{s_*}2=\min p_\Phi$. If an ergodic $\mu$ carried by $A_0$
attains $\min p_\Phi$, the display with $s=s_*$ is an equality, so $(\phi_\alpha)_*\mu$ is an equilibrium state of
$\Phi^\alpha+s_*\one_{[O]}$, equal to $\nu_*$ by uniqueness (F1), and $\mu=(\psi_\alpha)_*\nu_*$. The strict inequality is
Proposition~\ref{prop:convex}(iii) and Theorem~\ref{thm:A}(a).
\end{proof}

\section{Two classes of bilateral potentials}\label{sec:classes}

We define now two classes of bilateral potentials: those that read only types, and those that read labels inside a
window.
The first class consists of the type potentials $\Phi_g$ of Example~\ref{ex:bil}(a). Each of them is determined by
a function $g$ on the full shift $\Sigma_2$, where computations are easier. They provide most of our examples, and also the
perturbations of $\Phi=0$ used in the proof of Theorem~\ref{thm:C}.

\begin{definition}\label{def:type}
For $g\in C^\theta(\Sigma_2,\R)$ put $T(g):=\Phi_g=g\circ\typ$ (recall Example~\ref{ex:bil}(a)).
\end{definition}
Recall that $L=\log M$. On $\Sigma_2$ let
$\kappa:=L\one_{[O]}$, $\bar\kappa:=L\one_{[C]}$, and $\Delta_{\typ}(g):=P_{\Sigma_2}(g+\kappa)-P_{\Sigma_2}(g+\bar\kappa)$.
The weight $\kappa$ counts the $M$ labels available to each opening symbol of $\Sigma_\alpha$.

These weights allow us to study type potentials on $\Sigma_2$. By the following lemma, the auxiliary pressures of
$\Phi_g$ are the pressures of $g+\kappa$ and $g+\bar\kappa$, and the type maps send the equilibrium states of its two pullbacks
to those of $g+\kappa$ and $g+\bar\kappa$. The lemma also identifies the type potentials with a closed subspace $\Zc$ of $\Bc$
isometric to $C^\theta(\Sigma_2,\R)$.

\begin{lemma}\label{lem:type}
$T$ is a linear isometry of $C^\theta(\Sigma_2,\R)$ onto a closed subspace $\Zc\subset\Bc$ that is complemented in
$C^\theta(\Sigma_D,\R)$, and $\Phi_g$ is cohomologous to a constant if and only if $g$ is. The pullbacks are
$\Phi_g^\alpha=g\circ\typ_\alpha$ and $\Phi_g^\beta=g\circ\typ_\beta$, and
\[
P_\alpha(\Phi_g)=P_{\Sigma_2}(g+\kappa),\quad P_\beta(\Phi_g)=P_{\Sigma_2}(g+\bar\kappa),\quad
(\typ_\alpha)_*\mu_{\Phi_g^\alpha}=\mu_{g+\kappa},\quad (\typ_\beta)_*\mu_{\Phi_g^\beta}=\mu_{g+\bar\kappa}.
\]
\end{lemma}

\begin{proof}
Since $\typ=\typ_\alpha\circ\hpa=\typ_\beta\circ\hpb$ and the type maps are $1$-Lipschitz,
$\Phi_g=(g\circ\typ_\alpha)\circ\hpa=(g\circ\typ_\beta)\circ\hpb$ with H\"older pullbacks.

The map
$s:\Sigma_2\to\Sigma_D$, $s(x)_k:=\alpha_1$ if $x_k=O$ and $s(x)_k:=\beta_1$ if $x_k=C$, takes values in $\Sigma_D$ (a
single label cannot be mismatched), commutes with $\sigma$, is isometric, and satisfies $\typ\circ s=\mathrm{id}$.
Hence $\|g\|=\|\Phi_g\circ s\|\le\|\Phi_g\|\le\|g\|$, and $\Phi\mapsto(\Phi\circ s)\circ\typ$ is a projection of norm one
of $C^\theta(\Sigma_D,\R)$ onto $\Zc$.

If $\Phi_g=k+\xi\circ\sigma-\xi$, composing with $s$ gives
$g=k+(\xi\circ s)\circ\sigma-\xi\circ s$; the converse follows by composing with $\typ$.

Each $t\in\{O,C\}^n$ is the type of exactly $M^{\#\{i:t_i=O\}}$ words $\gamma$ of $\Sigma_\alpha$, and
$\typ_\alpha([\gamma])=[t]$, so $\sup_{[\gamma]}S_n(g\circ\typ_\alpha)=\sup_{[t]}S_ng$. As $S_n\kappa=L\,\#\{i:t_i=O\}$ on
$[t]$, the partition functions satisfy $Z_n(\Sigma_\alpha,g\circ\typ_\alpha)=Z_n(\Sigma_2,g+\kappa)$ for every $n$, and
$P_\alpha(\Phi_g)=P_{\Sigma_2}(g+\kappa)$. Applying this to $g+s\chi$ and differentiating at $s=0$ (F2) gives
$\int\chi\circ\typ_\alpha\,d\mu_{g\circ\typ_\alpha}=\int\chi\,d\mu_{g+\kappa}$ for every $\chi\in C^\theta(\Sigma_2,\R)$,
which is the identity for the measures. The $\beta$ side is symmetric.
\end{proof}

The class $\Bc$ is larger than $\Zc$, even modulo cohomology: for $a\neq0$ the potential $\Phi_a$ of
Example~\ref{ex:bil}(b) is not cohomologous to any type potential, since $(\alpha_1\beta_1)^\infty$ and
$(\alpha_2\beta_2)^\infty$ have the same type sequence, and the averages of $\Phi_a$ on them are $a/2$ and $0$ (F3).

The second class contains potentials such as $\Phi_a$, which do read labels, but only those of brackets matched
inside a fixed window.

\begin{definition}\label{def:vis}
Let $n\ge1$. The space $\Vc_n$ of \emph{label-visible potentials of order $n$} consists of the functions
$x\mapsto F(V_{[0,n-1]}(x))$ on $\Sigma_D$, with $F:W_n\to\R$ arbitrary.
\end{definition}

Label-visible potentials of order $n$ are exactly the bilateral potentials that depend only on the coordinates in
$[0,n)$. The next lemma proves this, computes the dimension of $\Vc_n$, and shows that the pullbacks to both shadows are
given by the same function $F$ of the visible data. Together with $\Zc$, the spaces $\Vc_n$ are our main examples of subspaces
of $\Bc$ in which Theorem~\ref{thm:B} remains valid (Remark~\ref{rmk:spaces}).

\begin{lemma}\label{lem:vis}
For every $n\ge1$, $\Vc_n=\Bc\cap F_n(\Sigma_D)$, where $F_n(\Sigma_D)$ is the space of functions of $x_{[0,n)}$. The map
$F\mapsto F\circ V_{[0,n-1]}$ is injective, so $\dim\Vc_n=|W_n|$, and $\Vc_n\subset\Vc_{n+1}$. For
$\Phi=F\circ V_{[0,n-1]}$ the pullbacks are $\zeta\mapsto F(V_{[0,n-1]}(\zeta))$ on $\Sigma_\alpha$ and on $\Sigma_\beta$.
\end{lemma}

\begin{proof}
Let $\Phi=F\circ V_{[0,n-1]}$. It is locally constant, hence H\"older. The pairs matched in $x_{[0,n)}$ consist of
matched symbols of $x$ (Lemma~\ref{lem:window}(c)), so changing labels of unmatched symbols does not change $\Phi(x)$,
and $\Phi\in\Bc$; the formula for the pullbacks is Lemma~\ref{lem:window}(d).

Conversely, let $\Phi\in\Bc$ depend only
on $x_{[0,n)}$, and let $w,w'\in\Lc_n(\Sigma_D)$ have $V_n^D(w)=V_n^D(w')$. The points $\beta_1^\infty.w\,\alpha_1^\infty$
and $\beta_1^\infty.w'\alpha_1^\infty$ differ only in labels of unmatched symbols, as in the proof of
Lemma~\ref{lem:bil}(a); so $\Phi$ takes the same value on $[w]$ and $[w']$, and $\Phi=F\circ V_{[0,n-1]}$ for a function
$F$ on the image of $V_n^D$, which is $W_n$ by Lemma~\ref{lem:window}(d). This also shows injectivity. Finally
$V_{[0,n-1]}(x)$ is determined by $V_{[0,n]}(x)$ (Lemma~\ref{lem:window}(c)).
\end{proof}

We illustrate the results of Section~\ref{sec:main} with the simplest potentials, those that depend only on whether the zeroth
symbol is opening or closing. For them the pressures are explicit, and the only ones with more than one equilibrium state are
the constants, that is, Krieger's case up to an additive constant.

\begin{example}\label{ex:order1}
For $a,b\in\R$ and $g=a\one_{[O]}+b\one_{[C]}$, Lemma~\ref{lem:type} and (F5) give $P_\alpha(\Phi_g)=\log(Me^a+e^b)$ and
$P_\beta(\Phi_g)=\log(e^a+Me^b)$, so $P_{\Sigma_D}(\Phi_g)=\log\max\{Me^a+e^b,\ e^a+Me^b\}$. The equilibrium state is
unique unless $a=b$, that is, unless $\Phi_g$ is constant; along $t\mapsto t\one_{[O]}$ it is carried by $A_\beta$ for
$t<0$ and by $A_\alpha$ for $t>0$. For $\Phi\equiv0$ one recovers Krieger's case: $P_\alpha=P_\beta=\log(M+1)$, and
$p_0(s)=\log(Me^s+1)-\frac s2$ is minimal at $s=-L$, so $P_{A_0}(0)=\log(2\sqrt M)$.
\end{example}

\section{Proof of Theorem~\ref{thm:B}}\label{sec:wall}

Put $\Delta:=P_\alpha-P_\beta:\Bc\to\R$. By Theorem~\ref{thm:A}, $G=\Delta^{-1}(0)$. For type potentials,
$\Delta(\Phi_g)=\Delta_{\typ}(g)$ by Lemma~\ref{lem:type}.

Theorem~\ref{thm:B} is thus a statement about the zero set of $\Delta$. The following lemma contains what we need to
know about this function: it is real-analytic, its derivative in the direction $\one_{[O]}$ is positive, and it changes sign
exactly once along each line in that direction. The first two facts make $G$ a submanifold, and the last one makes it a
graph.

\begin{lemma}\label{lem:Delta}
\begin{enumerate}[label=\textup{(\alph*)}]
\item $P_\alpha$, $P_\beta$ and $\Delta$ are real-analytic on $\Bc$, $|\Delta|<L$, and
$D\Delta(\Phi)(\one_{[O]})=\delta_\alpha(\Phi)+\delta_\beta(\Phi)-1>0$ for every $\Phi\in\Bc$.
\item For every $\Phi\in\Bc$, the function $t\mapsto\Delta(\Phi+t\one_{[O]})$ is strictly increasing on $\R$, and tends
to $\pm L$ as $t\to\pm\infty$.
\end{enumerate}
\end{lemma}

\begin{proof}
(a) $P_\alpha$ and $P_\beta$ are real-analytic, as compositions of the real-analytic pressures (F2) with the bounded
linear pullbacks (Lemma~\ref{lem:bil}). The pullbacks of $\one_{[O]}$ are $\one_{[O]}$, so
$D\Delta(\Phi)(\one_{[O]})=\mu_{\Phi^\alpha}([O])-\mu_{\Phi^\beta}([O])=\delta_\alpha+\delta_\beta-1$, which is positive by
Proposition~\ref{prop:convex}(ii); $|\Delta|<L$ is Proposition~\ref{prop:convex}(iii).

(b) Write $q:=q_\Phi$. Since $q_{\Phi+t\one_{[O]}}(s)=q(s+t)$, Proposition~\ref{prop:convex} gives
\[
\Delta(\Phi+t\one_{[O]})=q(t)-q(t-2L)-L=\int_{t-2L}^{t}\bigl(q'(s)-\tfrac12\bigr)\,ds,
\]
which is strictly increasing in $t$ because $q'$ is. As $0<q'<1$, $q(s)\ge\Phi^\alpha(\alpha_1^\infty)+s$ and
$q(s)\ge\Phi^\alpha(\beta^\infty)$, the increasing function $q'$ tends to $1$ at $+\infty$ and to $0$ at $-\infty$; hence
$\Delta(\Phi+t\one_{[O]})\to\pm L$ as $t\to\pm\infty$.
\end{proof}

\begin{proof}[Proof of Theorem~\ref{thm:B}]
(a) $G=\Delta^{-1}(0)$ is closed, and $D\Delta$ vanishes nowhere by Lemma~\ref{lem:Delta}(a); apply the implicit function theorem
for real-analytic maps between Banach spaces \cite[Ch.~I]{Lan}.

(b) By Lemma~\ref{lem:Delta}(b), $t\mapsto\Delta(\Phi+t\one_{[O]})$ has exactly one zero. Given $\Hc$, let $\tau(\Psi)$ be
the zero of $t\mapsto\Delta(\Psi+t\one_{[O]})$ for $\Psi\in\Hc$; since $\partial_t\Delta(\Psi+t\one_{[O]})>0$, $\tau$ is
real-analytic by the implicit function theorem for Banach spaces. Every $\Phi\in\Bc$ is uniquely $\Psi+s\one_{[O]}$ with $\Psi\in\Hc$, $s\in\R$, and $\Phi\in G$ if
and only if $s=\tau(\Psi)$.

(c) By (b), $G$ contains no segment in the direction $\one_{[O]}$, so it has empty interior; it is closed by (a). By
Theorem~\ref{thm:A}(a), $P_{\Sigma_D}=P_\alpha$ on the open set $\{\Delta>0\}$ and $P_{\Sigma_D}=P_\beta$ on
$\{\Delta<0\}$, and both are real-analytic by Lemma~\ref{lem:Delta}(a).

(d) Let $\Phi\in G$ and $\Phi_t:=\Phi+t\one_{[O]}$. By Lemma~\ref{lem:Delta}(b), $\Delta(\Phi_t)$ has the sign of $t$.
So, by Theorem~\ref{thm:A}, $P_{\Sigma_D}(\Phi_t)$ equals $P_\alpha(\Phi_t)$ for $t\ge0$ and $P_\beta(\Phi_t)$ for $t\le0$,
and for $t\neq0$ the potential $\Phi_t$ has a unique equilibrium state $\mu_t$. The derivatives at $t=0$ of
$P_\alpha(\Phi_t)$ and $P_\beta(\Phi_t)$ are $\mu_{\Phi^\alpha}([O])=\delta_\alpha(\Phi)=\hat\mu_\alpha([O])$ and
$\mu_{\Phi^\beta}([O])=1-\delta_\beta(\Phi)=\hat\mu_\beta([O])$ (F2), and $\hat\mu_\beta([O])<\hat\mu_\alpha([O])$ by
Lemma~\ref{lem:Delta}(a).

For $t>0$, \eqref{eq:ident} gives $\mu_t=(\psi_\alpha)_*\mu_{\Phi^\alpha+t\one_{[O]}}$, so
$\mu_t([O])=\mu_{\Phi^\alpha+t\one_{[O]}}([O])=q_\Phi'(t)\to q_\Phi'(0)=\delta_\alpha(\Phi)$ as $t\downarrow0$. Let $\mu$ be a
weak$^*$ limit of $\mu_{t_k}$ for some $t_k\downarrow0$. Since $\Phi_{t_k}\to\Phi$ uniformly, $\mu$ is an equilibrium
state of $\Phi$ (F6), so $\mu=\lambda\hat\mu_\alpha+(1-\lambda)\hat\mu_\beta$ for some $\lambda\in[0,1]$ by
Theorem~\ref{thm:A}(c). As $\one_{[O]}$ is continuous, $\mu([O])=\delta_\alpha(\Phi)$, that is,
$(1-\lambda)\bigl(1-\delta_\beta(\Phi)-\delta_\alpha(\Phi)\bigr)=0$, and $\lambda=1$ by Lemma~\ref{lem:Delta}(a). Since
$\mathcal{M}(\Sigma_D)$ is weak$^*$ compact, $\mu_t\to\hat\mu_\alpha$ as $t\downarrow0$. The case $t\uparrow0$ is symmetric, with
$\mu_t([O])=\mu_{\Phi^\beta+t\one_{[O]}}([O])\to1-\delta_\beta(\Phi)$.
\end{proof}

\begin{figure}[ht]
\centering\includegraphics[width=\textwidth]{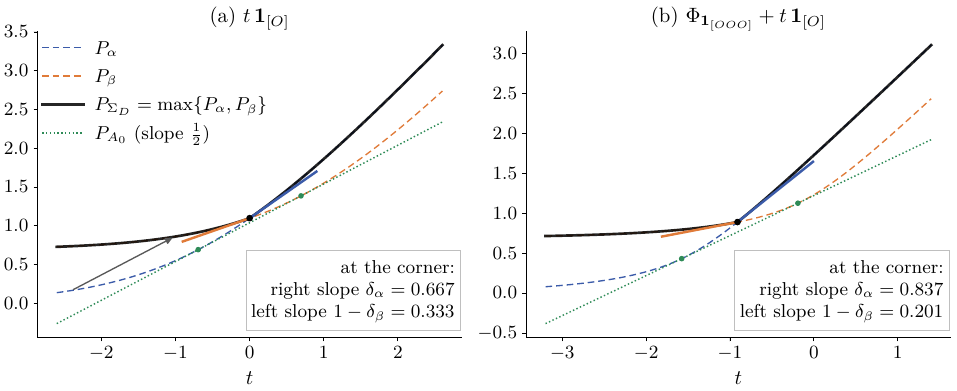}
\caption{Pressure along the opening direction for $M=2$: (a) $\Phi=0$ (Example~\ref{ex:order1}; Krieger's case at
$t=0$); (b) $\Phi=\Phi_{\one_{[OOO]}}$ (Example~\ref{ex:witness}). Dashed: the two branches $P_\alpha$, $P_\beta$;
dotted: the neutral pressure $P_{A_0}$, tangent to both. The grey arrow in (a) is the translation $(2\log M,\log
M)$.}\label{fig:pressure}
\end{figure}

Theorem~\ref{thm:B}(d) describes the pressure near a point of $G$. In terms of the function $q_\Phi$ of
Proposition~\ref{prop:convex}, we can describe it along the whole line $\Phi+\R\one_{[O]}$.

\begin{remark}\label{rmk:pressure}
For $\Phi\in\Bc$, Theorem~\ref{thm:A}(a) and Lemma~\ref{lem:dual} give
\[
P_{\Sigma_D}(\Phi+t\one_{[O]})=\max\{q_\Phi(t),\ q_\Phi(t-2L)+L\}\qquad(t\in\R):
\]
the upper envelope of a strictly convex real-analytic function and its translate by $(2L,L)$. By
Theorem~\ref{thm:B}, it is real-analytic except at the unique $t_0$ with $\Phi_0:=\Phi+t_0\one_{[O]}\in G$, where its
slope jumps by $\delta_\alpha(\Phi_0)+\delta_\beta(\Phi_0)-1>0$. The line $t\mapsto\min p_\Phi+\frac t2$ is tangent to both
branches, at $s_*$ and at $s_*+2L$, and by Corollary~\ref{cor:A0} it is $t\mapsto P_{A_0}(\Phi+t\one_{[O]})$. See
Figure~\ref{fig:pressure}.
\end{remark}

The last remark of this section concerns the choice of the space of potentials. Theorem~\ref{thm:B} remains true in
suitable closed subspaces of $\Bc$, a fact that we use in Section~\ref{sec:noniso}. We also record two questions about
$C^\theta(\Sigma_D,\R)$ that we do not know how to answer.

\begin{remark}\label{rmk:spaces}
Theorem~\ref{thm:B} holds verbatim for every closed subspace $E\subset\Bc$ containing $\one_{[O]}$, with $G\cap E$ in
place of $G$. For $E=\Zc$ and $E=\Vc_n$, which are complemented in $C^\theta(\Sigma_D,\R)$ (Lemmas~\ref{lem:type}
and~\ref{lem:vis}), $G\cap E$ is a real-analytic submanifold of $C^\theta(\Sigma_D,\R)$ by the implicit function theorem for Banach spaces. A general
$\Phi\in C^\theta(\Sigma_D,\R)$ is not bilateral (Example~\ref{ex:bil}(c)); we do not know whether $\Bc$ is complemented
in $C^\theta(\Sigma_D,\R)$, nor whether the set of potentials with more than one equilibrium state has codimension one in
all of $C^\theta(\Sigma_D,\R)$.
\end{remark}

\section{Proof of Theorem~\ref{thm:C}}\label{sec:noniso}

By Theorem~\ref{thm:A} and (F1), the two equilibrium states of a potential in $G$ are Bernoulli, and by Ornstein's
theorem (F7) they are isomorphic exactly when their entropies coincide. We therefore study the difference of the two entropies
along $G$. Since both states have the same free energy, this difference can be written with integrals only, and in this form
it makes sense for every $\Phi\in\Bc$.

\begin{definition}\label{def:Gamma}
For $\Phi\in\Bc$ put $\Gamma(\Phi):=\int\Phi^\beta\,d\mu_{\Phi^\beta}-\int\Phi^\alpha\,d\mu_{\Phi^\alpha}$.
\end{definition}

For $\Phi\in G$, Theorem~\ref{thm:A} gives $h(\hat\mu_\alpha)=h(\mu_{\Phi^\alpha})=P-\int\Phi^\alpha d\mu_{\Phi^\alpha}$
and $h(\hat\mu_\beta)=P-\int\Phi^\beta d\mu_{\Phi^\beta}$, with $P$ the common pressure; hence
\[
\Gamma(\Phi)=h(\hat\mu_\alpha)-h(\hat\mu_\beta)\qquad(\Phi\in G).
\]
For type potentials, Lemma~\ref{lem:type} gives $\Gamma(\Phi_g)=\int g\,d\mu_{g+\bar\kappa}-\int g\,d\mu_{g+\kappa}$.

The next proposition gives the property of $\Gamma$ that we need. Analyticity will allow us to deduce
Theorem~\ref{thm:C} from a single potential in $G$ with $\Gamma\neq0$.

\begin{proposition}\label{prop:Gamma}
$\Gamma$ is real-analytic on $\Bc$.
\end{proposition}

\begin{proof}
By the formula for the derivative (F2), $\Gamma(\Phi)=DP_{\Sigma_\beta}(\Phi^\beta)(\Phi^\beta)-DP_{\Sigma_\alpha}(\Phi^\alpha)(\Phi^\alpha)$, and the
pullbacks are bounded and linear.
\end{proof}

By the proof below, Theorem~\ref{thm:C} reduces to the existence of one potential in $G$ with $\Gamma\neq0$. We find it
near Krieger's point $\Phi=0$, which lies in $G$ and satisfies $\Gamma(0)=0$, by moving along $G$ inside the type
potentials. Let $p:=\frac M{M+1}$, $q:=\frac1{M+1}$, and let $\mu_\kappa,\mu_{\bar\kappa}$ (the equilibrium states of
$\kappa$, $\bar\kappa$) be the Bernoulli measures on $\Sigma_2$ with $\mu([O])=p$, resp.\ $q$; by (F5),
$P_{\Sigma_2}(\kappa)=P_{\Sigma_2}(\bar\kappa)=\log(M+1)$, so $\Delta_{\typ}(0)=0$. Let
$D_0:=D\Delta_{\typ}(0):C^\theta(\Sigma_2,\R)\to\R$, that is $D_0(g)=\int g\,d\mu_\kappa-\int g\,d\mu_{\bar\kappa}$; thus
$D_0(\one_{[O]})=p-q>0$, and $\ker D_0$ is the tangent hyperplane at $0$ of $\Delta_{\typ}^{-1}(0)$. By
Theorem~\ref{thm:B}(b) in $\Zc$ (Remark~\ref{rmk:spaces}), there is a real-analytic $\tau_0:\ker D_0\to\R$ such that, for
every $g\in\ker D_0$,
\[
\hat g:=g+\tau_0(g)\one_{[O]}
\]
is the unique point of $\Delta_{\typ}^{-1}(0)$ on the line $g+\R\one_{[O]}$; equivalently, $\Phi_{\hat g}$ is the unique
point of $G$ on the line $\Phi_g+\R\one_{[O]}$. In particular $\tau_0(0)=0$. Finally, let
$\varsigma:C^\theta(\Sigma_2,\R)\to\R$ be the continuous quadratic form
$\varsigma(g):=\sigma^2_{\mu_\kappa}(g)-\sigma^2_{\mu_{\bar\kappa}}(g)$.

The following lemma describes $\tau_0$ and $\Gamma$ near Krieger's point. Both vanish there to first order, and their
second-order terms are multiples of the same quadratic form $\varsigma$. Hence, to find a point of $G$ with $\Gamma\neq0$, it
suffices to find $g\in\ker D_0$ with $\varsigma(g)\neq0$.

\begin{lemma}\label{lem:expansion}
As $g\to0$ in $\ker D_0$,
\[
\tau_0(g)=-\frac{\varsigma(g)}{2(p-q)}+O(\|g\|^3),\qquad
\Gamma(\Phi_{\hat g})=-\tfrac12\,\varsigma(g)+O(\|g\|^3).
\]
In particular $\Gamma(\Phi_{\hat g})=(p-q)\,\tau_0(g)+O(\|g\|^3)$.
\end{lemma}

\begin{proof}
Write $P:=P_{\Sigma_2}$. By Taylor's formula and (F2), for $\varphi,h\in C^\theta(\Sigma_2,\R)$,
\begin{align}
P(\varphi+h)&=P(\varphi)+\int h\,d\mu_\varphi+\tfrac12\sigma^2_{\mu_\varphi}(h)+O(\|h\|^3),\label{eq:T1}\\
\int h\,d\mu_{\varphi+h}&=\int h\,d\mu_\varphi+\sigma^2_{\mu_\varphi}(h)+O(\|h\|^3).\label{eq:T2}
\end{align}
Here \eqref{eq:T2} is the first-order Taylor expansion of $\varphi\mapsto DP(\varphi)(h)$, since
$\int h\,d\mu_{\varphi+h}=DP(\varphi+h)(h)$; equivalently, it is the derivative of \eqref{eq:T1} along $s\mapsto\varphi+sh$
at $s=1$. We use \eqref{eq:T1} for $\Delta_{\typ}$, which is a difference of pressures, and \eqref{eq:T2} for
$\Gamma(\Phi_h)=\int h\,d\mu_{h+\bar\kappa}-\int h\,d\mu_{h+\kappa}$, which is a difference of derivatives of the pressure
at the points $h+\bar\kappa$, $h+\kappa$. With $\varphi=\kappa,\bar\kappa$ and $P(\kappa)=P(\bar\kappa)$ they give
\begin{equation}\label{eq:T3}
\Delta_{\typ}(h)=D_0(h)+\tfrac12\varsigma(h)+O(\|h\|^3),\qquad\Gamma(\Phi_h)=-D_0(h)-\varsigma(h)+O(\|h\|^3).
\end{equation}

Let $h\in\ker D_0$. Differentiating the identity $\Delta_{\typ}(g+\tau_0(g)\one_{[O]})=0$ at $g=0$ in the direction $h$
gives $D_0(h)+D\tau_0(0)(h)\,(p-q)=0$, so $D\tau_0(0)=0$. Differentiating twice and using
$D^2\Delta_{\typ}(0)(h,h)=\varsigma(h)$ (F2) gives $\varsigma(h)+D^2\tau_0(0)(h,h)\,(p-q)=0$. Taylor's formula for the
real-analytic function $\tau_0$ gives the first expansion. Since $\hat g-g=\tau_0(g)\one_{[O]}=O(\|g\|^2)$ and $\varsigma$ is
a continuous quadratic form, $\varsigma(\hat g)=\varsigma(g)+O(\|g\|^3)$; moreover $D_0(\hat g)=(p-q)\tau_0(g)
=-\frac12\varsigma(g)+O(\|g\|^3)$. Inserting both into the second identity of \eqref{eq:T3} for $h=\hat g$ gives
$\Gamma(\Phi_{\hat g})=\frac12\varsigma(g)-\varsigma(g)+O(\|g\|^3)$.
\end{proof}

Before choosing such a $g$, we interpret $\Gamma$ geometrically: at a point $\Phi\in G$ it vanishes exactly when the
ray from $0$ through $\Phi$ is tangent to $G$ at $\Phi$. This interpretation is not needed for the proof of
Theorem~\ref{thm:C}.

\begin{remark}\label{rmk:radial}
For $\Phi,\Psi\in\Bc$, (F2) and the linearity of the pullbacks give $DP_\alpha(\Phi)(\Psi)=\int\Psi^\alpha d\mu_{\Phi^\alpha}$, and
likewise for $P_\beta$. Taking $\Psi=\Phi$,
\[
\Gamma(\Phi)=-D\Delta(\Phi)(\Phi)=-\frac{d}{ds}\Delta(s\Phi)\Big|_{s=1}\qquad(\Phi\in\Bc).
\]
Since $D\Delta(\Phi)(\one_{[O]})>0$ (Lemma~\ref{lem:Delta}), $G$ is a hypersurface with $T_\Phi G=\ker D\Delta(\Phi)$ for
$\Phi\in G$. Hence, for $\Phi\in G$, $\Gamma(\Phi)=0$ if and only if the ray $\{s\Phi:s>0\}$, which issues from Krieger's
point $0\in G$, is tangent to $G$ at $\Phi$; and $\Gamma$ vanishes on an open subset of $G$ if and only if that subset is
locally invariant under the dilations $\Phi\mapsto s\Phi$. In particular, if $\Gamma$ vanished on all of $G$, then
$G$ would be invariant under these dilations, and the function $\tau$ of Theorem~\ref{thm:B}(b) would satisfy
$\tau(s\Psi)=s\tau(\Psi)$ for all $s>0$; being differentiable at $0$, it would be linear, and $G$ would be a hyperplane. The
last identity of Lemma~\ref{lem:expansion} makes this
quantitative: to second order, $\Gamma$ on $G$ is proportional to the height of $G$ above its tangent hyperplane at $0$,
so the non-vanishing of $\Gamma$ near $0$ is the curvature of $G$ at Krieger's point, measured by $\varsigma$. For type
potentials $\Phi_g$ of order two, $G$ is the hyperplane $\{u=z\}$ through $0$ (Proposition~\ref{prop:order2}
below, where $u$ and $z$ are the values of $g$ on $OO$ and $CC$), and $\Gamma=0$ there,
in accordance with Proposition~\ref{prop:Gammasym}(b). In thermodynamic terms: $s\mapsto P_\alpha(s\Phi)$ is convex, and its
tangent line at $s=1$ meets $\{s=0\}$ at $P_\alpha(\Phi)-\int\Phi^\alpha d\mu_{\Phi^\alpha}=h(\mu_{\Phi^\alpha})$; for $\Phi\in G$
both branches pass through $(1,P_{\Sigma_D}(\Phi))$, and $\Gamma(\Phi)$ is the difference of the two intercepts,
equivalently of the two slopes.
\end{remark}

We now look for $g\in\ker D_0$ with $\varsigma(g)\neq0$. Functions of two coordinates do not work, since $\Gamma$
vanishes along $G$ for them by Propositions~\ref{prop:order2} and~\ref{prop:Gammasym}(b) below. A simple function of three coordinates
does: it is enough to take $\one_{[OOO]}$ and correct it by a multiple of $\one_{[O]}$, so that it lies in $\ker D_0$. As a
consequence, $U$ has points arbitrarily close to $0$.

\begin{proposition}\label{prop:point}
Let $g_0:=\one_{[OOO]}-\varpi\one_{[O]}$, where $\one_{[OOO]}:=\one[x_0x_1x_2=OOO]$ and $\varpi:=p^2+pq+q^2$. Then
$g_0\in\ker D_0$ and
\[
\varsigma(g_0)=pq(p-q)(3-7pq)=\frac{M(M-1)(3M^2-M+3)}{(M+1)^5}>0.
\]
For $\varepsilon\in\R$ let $\Phi_\varepsilon:=\Phi_{\widehat{\varepsilon g_0}}$ be the unique point of $G$ on the line
$\Phi_{\varepsilon g_0}+\R\one_{[O]}$. Then
\[
\Gamma(\Phi_\varepsilon)=-\tfrac12\,\varsigma(g_0)\,\varepsilon^2+O(\varepsilon^3)\qquad(\varepsilon\to0).
\]
In particular there is $\varepsilon_0>0$ such that $\Phi_\varepsilon\in U$ for every $\varepsilon$ with
$0<|\varepsilon|<\varepsilon_0$.
\end{proposition}

\begin{proof}
The expansion is Lemma~\ref{lem:expansion} with $g=\varepsilon g_0$, since $\varsigma(\varepsilon g_0)=\varepsilon^2\varsigma(g_0)$;
and $\Phi_\varepsilon\in U$ means $\Gamma(\Phi_\varepsilon)\neq0$, since $\Gamma=h(\hat\mu_\alpha)-h(\hat\mu_\beta)$ on $G$. It
remains to compute $\varsigma(g_0)$. Now $D_0(\one_{[OOO]})=p^3-q^3=(p-q)\varpi$, so $g_0\in\ker D_0$. Let
$X_k:=\one[x_k=O]$, so $g_0=X_0X_1X_2-\varpi X_0$. Under $\mu_\kappa$ the $X_k$ are independent with mean $p$, so
$\Cov(g_0,g_0\circ\sigma^j)=0$ for $|j|\ge3$, and, using $\Cov(X_0X_1X_2,X_j)=p^3q$ for $j=0,1,2$ and
$\Cov(X_0,X_jX_{j+1}X_{j+2})=0$ for $j\ge1$,
\begin{gather*}
\Var(g_0)=p^3(1-p^3)-2\varpi p^3q+\varpi^2pq,\\
\Cov(g_0,g_0\circ\sigma)=p^4(1-p^2)-\varpi p^3q,\qquad\Cov(g_0,g_0\circ\sigma^2)=p^5q-\varpi p^3q.
\end{gather*}
Summing, $\sigma^2_{\mu_\kappa}(g_0)=M(4M^3-3M^2+M+1)/(M+1)^5$; exchanging $p$ and $q$ (note that $\varpi$ is
symmetric), $\sigma^2_{\mu_{\bar\kappa}}(g_0)=M(M^3+M^2-3M+4)/(M+1)^5$. The difference is
$pq(p-q)(3-7pq)$, which is positive since $pq\le\frac14$ and $p>q$.
\end{proof}

\begin{proof}[Proof of Theorem~\ref{thm:C}]
Let $\Phi\in G$. By Theorem~\ref{thm:A}, $(\Sigma_D,\sigma,\hat\mu_\alpha)$ is isomorphic to
$(\Sigma_\alpha,\sigma,\mu_{\Phi^\alpha})$, which is Bernoulli by (F1); likewise on the $\beta$ side. Entropy is an
isomorphism invariant, and Bernoulli systems with the same finite entropy are isomorphic by Ornstein's theorem (F7); this proves the first
statement.

On $G$, $h(\hat\mu_\alpha)-h(\hat\mu_\beta)=\Gamma$, so $U=G\cap\{\Gamma\neq0\}$, which is open in $G$ because $\Gamma$ is
continuous (Proposition~\ref{prop:Gamma}). By Theorem~\ref{thm:B}(b), $G=\{\Psi+\tau(\Psi)\one_{[O]}:\Psi\in\Hc\}$ for a
closed hyperplane $\Hc$ and a real-analytic $\tau:\Hc\to\R$, and $j:\Hc\to G$, $j(\Psi):=\Psi+\tau(\Psi)\one_{[O]}$, is a
homeomorphism. Hence $\gamma:=\Gamma\circ j$ is real-analytic on the connected space $\Hc$. The set of points of $\Hc$ at
which all derivatives of $\gamma$ vanish is closed, and it is open because $\gamma$ is the sum of its Taylor series near
each point; so either $\gamma\equiv0$, or this set is empty and the zero set of $\gamma$ has empty interior. By
Proposition~\ref{prop:point}, $G$ contains points with $\Gamma\neq0$, so $\gamma\not\equiv0$. Thus $\{\gamma\neq0\}$ is
dense in $\Hc$, and its image $U$ under $j$ is dense in $G$.
\end{proof}

Proposition~\ref{prop:point} gives points of $U$ near $0$, but it does not say how near. The next example determines
explicitly the point of $G$ on the line $\Phi_{\one_{[OOO]}}+\R\one_{[O]}$, and gives for $M=2$ the approximate entropies of its
two equilibrium states, which are different.

\begin{example}\label{ex:witness}
Let $g_t:=\one_{[OOO]}+t\one_{[O]}$ ($t\in\R$). The line $t\mapsto\Phi_{g_t}$ meets $G$ at $t_*=\log u_*$, where $u_*$ is
the unique root in $(1/e,\,2/(e+1))$ of
\[
Q(u):=M(e-1)(e+1)^2u^2-\bigl(eM^2+2M(e^2+e-1)+e\bigr)u+M^2+(e+1)M+1,
\]
and $P_{\Sigma_D}(\Phi_{g_{t_*}})=\log\bigl((M+1)u_*/((e+1)u_*-1)\bigr)$. For $M=2$: $t_*\approx-0.909944$,
$P_{\Sigma_D}\approx0.888272$, $h(\hat\mu_\alpha)\approx0.98290$ and $h(\hat\mu_\beta)\approx1.04453$, so
$\Gamma\approx-0.0616$ and $\Phi_{g_{t_*}}\in U$. Since $g_t=g_0+(t+\varpi)\one_{[O]}$, this is the point $\varepsilon=1$ of
the curve $\varepsilon\mapsto\Phi_\varepsilon$ of Proposition~\ref{prop:point}. The value of $\Gamma$ is computed numerically
from (F5) and is not used in the proof of Theorem~\ref{thm:C}; the second-order term of Proposition~\ref{prop:point} at
$\varepsilon=1$, $-\frac12\varsigma(g_0)=-\frac{13}{243}\approx-0.0535$, already has the correct sign and order of magnitude.
\end{example}

\begin{proof}
For $v>0$ let $\lambda(v):=\exp P_{\Sigma_2}(\one_{[OOO]}+(\log v)\one_{[O]})$. By (F5), $\lambda(v)$ is the Perron root of
the transfer matrix indexed by $OO,OC,CO,CC$,
\[
\begin{pmatrix}ev&v&0&0\\0&0&v&v\\1&1&0&0\\0&0&1&1\end{pmatrix},
\]
whose characteristic polynomial is $\lambda\,\chi_v(\lambda)$ with
$\chi_v(\lambda):=\lambda^3-(1+ev)\lambda^2+(e-1)v\lambda+(e-1)v^2$.
Put $u:=e^t$. By Lemma~\ref{lem:type}, $P_\alpha(\Phi_{g_t})=\log\lambda(Mu)$ and, since $g_t+\bar\kappa=L+\one_{[OOO]}+(t-L)\one_{[O]}$,
$P_\beta(\Phi_{g_t})=L+\log\lambda(u/M)$. Suppose $\Phi_{g_t}\in G$, and put $\Lambda:=\lambda(Mu)=M\lambda(u/M)$. Then
$\chi_{Mu}(\Lambda)=0$ and $M^3\chi_{u/M}(\Lambda/M)=0$, that is,
\begin{gather*}
\Lambda^3-(1+eMu)\Lambda^2+(e-1)Mu\Lambda+(e-1)M^2u^2=0,\\
\Lambda^3-(M+eu)\Lambda^2+(e-1)Mu\Lambda+(e-1)Mu^2=0.
\end{gather*}
Subtracting gives $(M-1)\bigl((1-eu)\Lambda^2+(e-1)Mu^2\bigr)=0$; so $eu>1$ and $\Lambda^2=(e-1)Mu^2/(eu-1)$.
Substituting this into the second equation yields a linear equation for $\Lambda$, whose solution is
$\Lambda=(M+1)u/((e+1)u-1)$; equating the two expressions for $\Lambda^2$ gives $Q(u)=0$. Moreover $u>1/e$, and
$\Lambda\ge1+Mu$ because $g_t+\kappa\ge(t+L)\one_{[O]}$ and $P_{\Sigma_2}(s\one_{[O]})=\log(1+e^s)$; this inequality reads
$Q_1(u):=M(e+1)u^2+(e-2M)u-1\le0$, and since $Q_1(0)<0<Q_1(2/(e+1))=(e-1)/(e+1)$, it forces $u<2/(e+1)$. Finally
$Q(1/e)=M(e-1)/e^2>0>Q(2/(e+1))=-(e-1)(M^2-(e-1)M+1)/(e+1)$, so $Q$ has exactly one root in $(1/e,2/(e+1))$. By
Theorem~\ref{thm:B}(b) the line meets $G$, so $u_*:=e^{t_*}$ is that root. The numerical values follow from (F5).
\end{proof}

\section{Symmetries and further examples}\label{sec:sym}

On parts of the wall the two equilibrium states are exchanged by a symmetry. Two involutions of $\Sigma_2$ force
balance: reversal of time combined with the exchange of types, which comes from an involution of $\Sigma_D$, and the
exchange of types alone, which does not.

We start by fixing notation. The first of these involutions is $R$, which is induced by the involution $\iota$ of
$\Sigma_D$, and the second one is $\Sw$; the maps $\Ra$ and $\Sa$ are their counterparts between the two shadows. The sets $S$
and $S_{\Sw}$ consist of the functions on $\Sigma_2$ that are invariant under $R$, respectively $\Sw$, up to a coboundary.

\begin{definition}\label{def:sym}
Let $\bar\alpha_i:=\beta_i$, $\bar\beta_i:=\alpha_i$, $\bar O:=C$, $\bar C:=O$, and, from the alphabet of $\Sigma_\alpha$
to that of $\Sigma_\beta$, $\bar\alpha_i:=\beta_i$, $\bar\beta:=\alpha$. For $k\in\Z$ define
\begin{gather*}
\iota:\Sigma_D\to\Sigma_D,\quad (\iota x)_k:=\overline{x_{-k}};\\
R,\Sw,\Rev:\Sigma_2\to\Sigma_2,\quad (Rx)_k:=\overline{x_{-k}},\quad (\Sw x)_k:=\overline{x_k},\quad (\Rev x)_k:=x_{-k};\\
\Ra,\Sa:\Sigma_\alpha\to\Sigma_\beta,\quad (\Ra\zeta)_k:=\overline{\zeta_{-k}},\quad (\Sa\zeta)_k:=\overline{\zeta_k}.
\end{gather*}
Let $S$, resp.\ $S_{\Sw}$, be the set of $g\in C^\theta(\Sigma_2,\R)$ with $g\circ R\sim g$, resp.\ $g\circ\Sw\sim g$.
\end{definition}

For example, if $x_{[0,2]}=\alpha_1\alpha_2\beta_2$ then $(\iota x)_{[-2,0]}=\alpha_2\beta_2\beta_1$: reading a Dyck word
backwards while exchanging each bracket with its partner gives a Dyck word.

The following proposition deals with the first involution. Since $\iota$ exchanges opening and closing brackets, it
exchanges the two shadows, and hence the two auxiliary pressures. A potential that is invariant under $\iota$, up to a suitable
coboundary, therefore lies in $G$, and $\iota$ exchanges its two equilibrium states, as happens with Krieger's measures for
$\Phi=0$. Part (c) applies this to the type potentials $\Phi_g$ with $g\in S$.

\begin{proposition}\label{prop:mirror}
\begin{enumerate}[label=\textup{(\alph*)}]
\item $\iota$ is an isometric involution of $\Sigma_D$ with $\iota\circ\sigma=\sigma^{-1}\circ\iota$,
$\typ\circ\iota=R\circ\typ$, $H_n\circ\iota=H_{1-n}-H_1$ $(n\in\Z)$, $\iota(A_\alpha)=A_\beta$, $\iota(A_0)=A_0$,
$\iota(B_\alpha)=B_\beta$ and $\hpb\circ\iota=\Ra\circ\hpa$. For $\Phi\in\Bc$, $\Phi\circ\iota\in\Bc$ with
$(\Phi\circ\iota)^\alpha=\Phi^\beta\circ\Ra$ and $(\Phi\circ\iota)^\beta=\Phi^\alpha\circ\Ra^{-1}$.
\item Let $\Phi\in\Bc$ satisfy $\Phi\circ\iota=\Phi+\xi\circ\sigma-\xi$, where $\xi\in C(\Sigma_D,\R)$ is constant on the
fibres of $\hpa$ (for instance $\xi\in\Bc$). Then $\Phi\in G$, $\delta_\alpha(\Phi)=\delta_\beta(\Phi)$, and
$\iota_*\hat\mu_\alpha=\hat\mu_\beta$.
\item $T(S)\subset G$, and for $g\in S$ the two ergodic equilibrium states of $\Phi_g$ are exchanged by $\iota$.
\end{enumerate}
\end{proposition}

\begin{proof}
(a) The anti-automorphism $w_1\cdots w_n\mapsto\bar w_n\cdots\bar w_1$ of the free monoid respects the relations
($\alpha_i\beta_j\mapsto\alpha_j\beta_i$ and $\delta_{ij}=\delta_{ji}$), so it preserves admissibility; hence
$\iota(\Sigma_D)=\Sigma_D$, and clearly $\iota^2=\mathrm{id}$, $n(\iota x,\iota y)=n(x,y)$, $\iota\circ\sigma=\sigma^{-1}\circ\iota$
and $\typ\circ\iota=R\circ\typ$. Since $c((\iota x)_k)=-c(x_{-k})$, summing gives $H_n\circ\iota=H_{1-n}-H_1$. This
exchanges the future and the past behaviour of heights, so $\iota(A_\alpha)=A_\beta$ and $\iota(A_0)=A_0$; and it turns
the condition ``$H_{k+1}=H_j<H_m$ for $j<m\le k$'' for the closing symbol of $x$ at $k$ into the same condition for the
opening symbol of $\iota x$ at $-k$ and the closing symbol at $-j$. So $\iota$ maps matched pairs to matched pairs,
exchanging the roles of openings and closings, and $\iota(B_\alpha)=B_\beta$. Both $\hpb\circ\iota$ and $\Ra\circ\hpa$
send $x$ to the point whose $k$-th symbol is $\beta_i$ if $x_{-k}=\alpha_i$ and $\alpha$ if $x_{-k}$ is closing.

Let $\Phi\in\Bc$. Then $\Phi\circ\iota$ is H\"older, and it is unchanged by changes of labels of unmatched symbols,
because $\iota$ maps unmatched symbols to unmatched symbols; so $\Phi\circ\iota\in\Bc$. Moreover
$\Phi\circ\iota=\Phi^\beta\circ\hpb\circ\iota=(\Phi^\beta\circ\Ra)\circ\hpa$, so $(\Phi\circ\iota)^\alpha=\Phi^\beta\circ\Ra$
by uniqueness of the pullbacks; and $\hpa\circ\iota=\Ra^{-1}\circ\hpb$ gives $(\Phi\circ\iota)^\beta=\Phi^\alpha\circ\Ra^{-1}$.

(b) Write $\xi=\xi^\alpha\circ\hpa$ with $\xi^\alpha\in C(\Sigma_\alpha,\R)$. By (a),
$(\Phi^\beta\circ\Ra)\circ\hpa=\Phi\circ\iota=(\Phi^\alpha+\xi^\alpha\circ\sigma-\xi^\alpha)\circ\hpa$, and $\hpa$ is onto, so
$\Phi^\beta\circ\Ra\sim\Phi^\alpha$ on $\Sigma_\alpha$. By time reversal (F4) with $J=\Ra$, $P_\beta(\Phi)=P_{\Sigma_\alpha}(\Phi^\beta\circ\Ra)=P_\alpha(\Phi)$
and $\mu_{\Phi^\alpha}=\mu_{\Phi^\beta\circ\Ra}=(\Ra^{-1})_*\mu_{\Phi^\beta}$. Since $\Ra^{-1}[C]=[O]$,
$\delta_\beta=\mu_{\Phi^\beta}([C])=\mu_{\Phi^\alpha}([O])=\delta_\alpha$. By Theorem~\ref{thm:A}(c), $\Phi$ has the two
ergodic equilibrium states $\hat\mu_\alpha,\hat\mu_\beta$. The measure $\iota_*\hat\mu_\alpha$ is invariant and ergodic,
and it has the same entropy as $\hat\mu_\alpha$, because $\iota$ conjugates $\sigma^{-1}$ with $\sigma$ and every invariant
measure has the same entropy for $\sigma$ and $\sigma^{-1}$ \cite[Thm~4.13]{Wal}; moreover
$\int\Phi\,d\iota_*\hat\mu_\alpha=\int\Phi\circ\iota\,d\hat\mu_\alpha=\int\Phi\,d\hat\mu_\alpha$. So it is an ergodic
equilibrium state carried by $\iota(A_\alpha)=A_\beta$, hence equal to $\hat\mu_\beta$.

(c) If $g\circ R=g+\eta\circ\sigma-\eta$, then $\Phi_g\circ\iota=(g\circ R)\circ\typ=\Phi_g+\xi\circ\sigma-\xi$ with
$\xi:=\eta\circ\typ=(\eta\circ\typ_\alpha)\circ\hpa$; apply (b).
\end{proof}

The next proposition deals with the second involution. Parts (a) and (b) show that the type potentials $\Phi_g$ with
$g\in S_{\Sw}$ also lie in $G$, and that their two equilibrium states are isomorphic. This time the two states are related by a
Borel map defined almost everywhere, and by (c) this map does not come from a symmetry of $\Sigma_D$ covering $\Sw$. Part (d)
is a criterion to decide whether a function in $S_{\Sw}$ also belongs to $S$.

\begin{proposition}\label{prop:swap}
\begin{enumerate}[label=\textup{(\alph*)}]
\item $\Delta_{\typ}(g\circ\Sw)=-\Delta_{\typ}(g)$ for every $g\in C^\theta(\Sigma_2,\R)$; hence $T(S_{\Sw})\subset G$.
\item For $g\in S_{\Sw}$, $\psi_\beta\circ\Sa\circ\phi_\alpha$ is an isomorphism of $(\Sigma_D,\sigma,\hat\mu_\alpha)$ onto
$(\Sigma_D,\sigma,\hat\mu_\beta)$, where $\hat\mu_\alpha,\hat\mu_\beta$ are the equilibrium states of $\Phi_g$.
\item No injective continuous shift-commuting map $\varphi:\Sigma_D\to\Sigma_D$ satisfies $\typ\circ\varphi=\Sw\circ\typ$.
\item For $g\in S_{\Sw}$: $g\in S$ if and only if $g\circ\Rev\sim g$, if and only if $g$ has the same sum along the
orbits of $\omega$ and of $\Rev\omega$ for every periodic $\omega\in\Sigma_2$.
\end{enumerate}
\end{proposition}

\begin{proof}
(a) $\Sw$ is a conjugacy of $(\Sigma_2,\sigma)$ with itself and $\kappa\circ\Sw=\bar\kappa$, so
$P(g\circ\Sw+\kappa)=P((g+\bar\kappa)\circ\Sw)=P(g+\bar\kappa)$, and likewise $P(g\circ\Sw+\bar\kappa)=P(g+\kappa)$. If
$g\circ\Sw\sim g$, then $\Delta_{\typ}(g)=\Delta_{\typ}(g\circ\Sw)=-\Delta_{\typ}(g)$, so $\Phi_g\in G$.

(b) Since $\typ_\beta\circ\Sa=\Sw\circ\typ_\alpha$, we have
$\Phi_g^\beta\circ\Sa=g\circ\Sw\circ\typ_\alpha\sim g\circ\typ_\alpha=\Phi_g^\alpha$. As $\Sa$ is a conjugacy of the full
shifts, $(\Sa)_*\mu_{\Phi_g^\alpha}=\mu_{\Phi_g^\beta}$. By (a), $\Phi_g\in G$, and \eqref{eq:ident} gives
$\mu_{\Phi^\alpha_g}(K_\alpha)=\mu_{\Phi^\beta_g}(K_\beta)=1$. Hence $X_0:=\phi_\alpha^{-1}(K_\alpha\cap\Sa^{-1}K_\beta)$ is an
invariant Borel set of full $\hat\mu_\alpha$-measure, and $\psi_\beta\circ\Sa\circ\phi_\alpha:X_0\to\psi_\beta(K_\beta\cap\Sa
K_\alpha)$ is a shift-commuting Borel bijection with inverse $\psi_\alpha\circ\Sa^{-1}\circ\phi_\beta$, which pushes
$\hat\mu_\alpha$ to $(\psi_\beta)_*\mu_{\Phi_g^\beta}=\hat\mu_\beta$.

(c) Let $\varphi$ be continuous and shift-commuting with $\typ\circ\varphi=\Sw\circ\typ$. The fixed points of $\Sigma_D$
are $\alpha_j^\infty$ and $\beta_i^\infty$, so $\varphi(\beta_i^\infty)=\alpha_{j(i)}^\infty$ and
$\varphi(\alpha_j^\infty)=\beta_{i'(j)}^\infty$ for some maps $i\mapsto j(i)$, $j\mapsto i'(j)$. Let
$x^{(i,j)}:=\beta_i^\infty.\alpha_j^\infty\in\Sigma_D$. By continuity and shift-commutation, $\varphi(x^{(i,j)})$ equals
$\alpha_{j(i)}$ at all sufficiently negative positions and $\beta_{i'(j)}$ at all sufficiently positive ones. Its type is
$\Sw(C^\infty.O^\infty)=O^\infty.C^\infty$, in which the symbol at $-k$ is matched with the symbol at $k-1$ for every
$k\ge1$; so $j(i)=i'(j)$ for all $i,j$. Hence $j(\cdot)$ is constant, $\varphi(\beta_1^\infty)=\varphi(\beta_2^\infty)$, and
$\varphi$ is not injective.

(d) Write $g\circ\Sw=g+\eta\circ\sigma-\eta$. Then
$g\circ R=(g\circ\Sw)\circ\Rev=g\circ\Rev+(\eta\circ\Rev)\circ\sigma^{-1}-\eta\circ\Rev$, and the last two terms form a
coboundary. Hence $g\circ R\sim g$ if and only if $g\circ\Rev\sim g$. The sum of $g\circ\Rev$ along the orbit of $\omega$
is the sum of $g$ along the orbit of $\Rev\omega$, so the periodic criterion is Liv\v sic's theorem (F3) applied to $g\circ\Rev-g$.
\end{proof}

The next example produces concrete functions with these symmetries from functions on the interval, through the coding
of the doubling map. It also shows that $S_{\Sw}$ is not contained in $S$: the function in (i) belongs to both sets, while the
one in (ii) belongs only to $S_{\Sw}$.

\begin{example}\label{ex:doubling}
Let $\pi:\Sigma_2\to[0,1]$, $\pi(x):=\sum_{k\ge0}\one[x_k=C]\,2^{-(k+1)}$, so that $\pi\circ\sigma=2\pi\pmod1$ and
$|\pi(x)-\pi(y)|\le d(x,y)$. For a Lipschitz $\varrho:[0,1]\to\R$ put $g_\varrho:=\varrho\circ\pi\in C^\theta(\Sigma_2,\R)$.
Since $\pi\circ\Sw=1-\pi$, if $\varrho(1-y)=\varrho(y)$ for all $y$ then $g_\varrho\circ\Sw=g_\varrho$ and $g_\varrho\in
S_{\Sw}$.
\begin{enumerate}[label=\textup{(\roman*)}]
\item $\varrho(y)=y(1-y)$: here $g_\varrho\in S$.
\item $\varrho(y)=\cos2\pi y$: here $g_\varrho\in S_{\Sw}\setminus S$.
\end{enumerate}
Neither potential is cohomologous to a constant: its averages on $O^\infty$ and $(OC)^\infty$ are $0$ and $\frac29$ in
(i), and $1$ and $-\frac12$ in (ii).
\end{example}

\begin{proof}
(i) Let $\omega$ be periodic of period $p$, $y_k:=\pi(\sigma^k\omega)$ and
$c_\omega(m):=\sum_{k=0}^{p-1}\one[\omega_k=C]\one[\omega_{k+m}=C]$. Then
$\sum_{k<p}y_k=c_\omega(0)$ and $\sum_{k<p}y_k^2=\sum_{j,l\ge0}2^{-(j+l+2)}c_\omega(l-j)$. Since
$c_{\Rev\omega}(m)=c_\omega(-m)=c_\omega(m)$, every quadratic polynomial has the same sum along the orbits of $\omega$ and
$\Rev\omega$; apply Proposition~\ref{prop:swap}(d). (ii) For $\omega=(OOOCOCC)^\infty$ and
$\Rev\omega=(CCOCOOO)^\infty$ the sums of $g_\varrho$ along the orbits are $-1.182367\ldots$ and $-1.098979\ldots$
(interval arithmetic); apply Proposition~\ref{prop:swap}(d). The averages are direct, using $\pi((OC)^\infty)=\frac13$ and
$\pi((CO)^\infty)=\frac23$.
\end{proof}

For functions of two consecutive coordinates the wall can be described completely, because the pressures are given by
$2\times2$ matrices. In this case coexistence occurs only for $g\in S$, so it is always explained by the involution $\iota$.
For functions of three coordinates this is no longer true, as we saw in Section~\ref{sec:noniso}.

\begin{proposition}\label{prop:order2}
Let $g\in C^\theta(\Sigma_2,\R)$ depend only on $(x_0,x_1)$, with values $u,v,w,z$ on $OO,OC,CO,CC$, and let
$N:=\one[x_0\neq x_1]$.
\begin{enumerate}[label=\textup{(\alph*)}]
\item $\Delta_{\typ}(g)=0$ $\iff$ $u=z$ $\iff$ $g\in S$.
\item If $u=z$, then $g\sim u+tN$ with $t:=\frac{v+w}2-u$; two such $g$ are cohomologous if and only if they have the
same $(u,t)$; and $P_{\Sigma_D}(\Phi_g)=u+\log\frac12\bigl((M+1)+\sqrt{(M-1)^2+4Me^{2t}}\bigr)$.
\end{enumerate}
In particular, at order two all coexistence is induced by $\iota$, and modulo cohomology and constants it forms the line
$\{tN:t\in\R\}$.
\end{proposition}

\begin{proof}
(a) If $u=z$, then $g\circ R\circ\sigma$, which takes the value $g(\bar x_1,\bar x_0)$ at $x$, equals $g$; as $g\circ
R\circ\sigma\sim g\circ R$, $g\in S$. If $g\in S$, then $\Delta_{\typ}(g)=0$ by Proposition~\ref{prop:mirror}(c). If
$\Delta_{\typ}(g)=0$: by (F5), $P(g+\kappa)$ and $P(g+\bar\kappa)$ are the logarithms of the Perron roots of
$\left(\begin{smallmatrix}Me^u&Me^v\\e^w&e^z\end{smallmatrix}\right)$ and
$\left(\begin{smallmatrix}e^u&e^v\\Me^w&Me^z\end{smallmatrix}\right)$, which have the same determinant $d$. A $2\times2$
matrix with determinant $d$ and an eigenvalue $\lambda\neq0$ has trace $\lambda+d/\lambda$, so equal Perron roots force
equal traces: $(M-1)(e^u-e^z)=0$.

(b) With $\xi:=\frac{v-w}2\one_{[C]}$, one checks $g=u+tN+\xi\circ\sigma-\xi$ on the four pairs. The averages of $u+tN$ on
$O^\infty$ and $(OC)^\infty$ are $u$ and $u+t$, which gives the classification (F3). For $tN+\kappa$ the transfer matrix
$\left(\begin{smallmatrix}M&Me^t\\e^t&1\end{smallmatrix}\right)$ has trace $M+1$ and determinant $M(1-e^{2t})$; the
formula follows from Theorem~\ref{thm:A}(a) and Lemma~\ref{lem:type}. The last sentence follows from (a), (b) and
Proposition~\ref{prop:mirror}(c).
\end{proof}

The examples of this section have so far been type potentials. The next one is the potential $\Phi_a$ of
Example~\ref{ex:bil}(b), which reads labels. It is invariant under $\iota$ up to a coboundary, so it lies in $G$ for every
$a\in\R$, and its pressure can still be computed explicitly.

\begin{example}\label{ex:labels}
Let $\Phi_a$ be as in Example~\ref{ex:bil}(b), and $\rho(a):=\frac12\bigl((M+1)+\sqrt{(M-1)(M+3)+4e^a}\bigr)$. Then
$\Phi_a\in G$, $P_{\Sigma_D}(\Phi_a)=\log\rho(a)$, $\delta_\alpha(\Phi_a)=\delta_\beta(\Phi_a)=\frac{\rho(a)-1}{2\rho(a)-M-1}$,
and the two equilibrium states of $\Phi_a$ are exchanged by $\iota$.
\end{example}

\begin{proof}
$\Phi_a\circ\iota\circ\sigma=\Phi_a$, so $\Phi_a\circ\iota=\Phi_a\circ\sigma^{-1}=\Phi_a+\xi\circ\sigma-\xi$ with
$\xi:=-\Phi_a\circ\sigma^{-1}\in\Bc$, and Proposition~\ref{prop:mirror}(b) applies. The transfer matrix of
$\Phi_a^\alpha=a\one_{[\alpha_1\beta]}$ (F5) has all entries $1$ except $e^a$ at $(\alpha_1,\beta)$. All its rows other
than that of $\alpha_1$ coincide, so the right Perron vector takes a value $r_1$ at $\alpha_1$ and a value $r_0$
elsewhere, with $\rho r_1=r_1+(M-1+e^a)r_0$ and $\rho r_0=r_1+Mr_0$; hence $r_1=(\rho-M)r_0$ and
$\rho^2-(M+1)\rho+1-e^a=0$. All columns other than that of $\beta$ coincide, so the left Perron vector takes a value
$l_0$ at every $\alpha_j$ and $l_\beta$ at $\beta$, with $\rho l_0=Ml_0+l_\beta$. The weights $l_sr_s$ give
$\mu_{\Phi_a^\alpha}([O])/\mu_{\Phi_a^\alpha}([\beta])=(\rho-1)/(\rho-M)$, which is the formula for $\delta_\alpha$.
\end{proof}

We return to the function $\Gamma$ of Definition~\ref{def:Gamma}. The next proposition shows that a potential in $G$
with $\Gamma\neq0$ cannot be found among the symmetric ones of this section.

\begin{proposition}\label{prop:Gammasym}
\begin{enumerate}[label=\textup{(\alph*)}]
\item $\Gamma(\Phi\circ\iota)=-\Gamma(\Phi)$ for every $\Phi\in\Bc$; in particular $\Gamma(\Phi)=0$ if $\Phi\circ\iota=\Phi$.
\item $\Gamma=0$ on $T(S)\cup T(S_{\Sw})$.
\end{enumerate}
\end{proposition}

\begin{proof}
(a) By Proposition~\ref{prop:mirror}(a) and time reversal (F4) with $J=\Ra$,
$\int(\Phi\circ\iota)^\alpha d\mu_{(\Phi\circ\iota)^\alpha}=\int\Phi^\beta\circ\Ra\,d(\Ra^{-1})_*\mu_{\Phi^\beta}=\int\Phi^\beta
d\mu_{\Phi^\beta}$, and symmetrically on the other side. (b) On $T(S)$ the two equilibrium states are exchanged by $\iota$
(Proposition~\ref{prop:mirror}(c)), which conjugates $\sigma$ with $\sigma^{-1}$; on $T(S_{\Sw})$ they are isomorphic
(Proposition~\ref{prop:swap}(b)). In both cases they have the same entropy.
\end{proof}

We now turn to the complement of $U$ in $G$. In all the examples so far in which the two entropies coincide, this is
due to one of the symmetries of this section. The following proposition shows that this is not always the case: near
$0$ there is a curve of potentials in $G$ whose two equilibrium states are isomorphic although, except at $\Phi=0$, the
potentials have neither of these symmetries.
(The $\Phi_{a,b}$ below are type potentials; they are not related to the potential $\Phi_a$ of
Example~\ref{ex:bil}(b).)
We use the notation of Section~\ref{sec:noniso}: $D_0$ and $\hat g$ are defined before Lemma~\ref{lem:expansion}, and
$g_0$ and $\varpi$ in Proposition~\ref{prop:point}.

\begin{proposition}\label{prop:nosym}
Let $h_0:=\one_{[CCC]}+\varpi\one_{[O]}$, where $\one_{[CCC]}:=\one[x_0x_1x_2=CCC]$. Then $h_0\in\ker D_0$. For
$(a,b)\in\R^2$ let $\Phi_{a,b}:=\Phi_{\hat g}$ with $g=ag_0+bh_0$, the unique point of $G$ on the line
$\Phi_{a\one_{[OOO]}+b\one_{[CCC]}}+\R\one_{[O]}$. There are a neighbourhood $W$ of $0$ in $\R^2$ and a real-analytic curve
$\mathcal C\subset W$ through $0$, tangent at $0$ to the line $\{a+b=0\}$, such that for every $(a,b)\in\mathcal C\setminus\{0\}$:
\begin{enumerate}[label=\textup{(\alph*)}]
\item $\Phi_{a,b}\in G\setminus U$, so the two ergodic equilibrium states of $\Phi_{a,b}$ are isomorphic;
\item $\Phi_{a,b}\circ\iota$ is not cohomologous to $\Phi_{a,b}$, and $\Phi_{a,b}\notin T(S)\cup T(S_{\Sw})$.
\end{enumerate}
\end{proposition}

\begin{proof}
Since $D_0(\one_{[CCC]})=q^3-p^3=-(p-q)\varpi$, $h_0\in\ker D_0$; and $ag_0+bh_0=a\one_{[OOO]}+b\one_{[CCC]}+(b-a)\varpi\one_{[O]}$, which
justifies the description of $\Phi_{a,b}$. Write $\hat g_{a,b}:=a\one_{[OOO]}+b\one_{[CCC]}+t(a,b)\one_{[O]}$ for the
corresponding point of $\Delta_{\typ}^{-1}(0)$; $t$ is real-analytic, and so is $\gamma(a,b):=\Gamma(\Phi_{a,b})$
(Proposition~\ref{prop:Gamma}). Recall that $\Gamma(\Phi_{g'})=\Gamma(\Phi_g)$ and $\Phi_{g'}\in G\iff\Phi_g\in G$ whenever
$g'-g$ is cohomologous to a constant, since then the pullbacks differ by a coboundary plus a constant.

\emph{Antisymmetry.} One has $\one_{[OOO]}\circ R=\one_{[CCC]}\circ\sigma^{-2}$, $\one_{[CCC]}\circ R=\one_{[OOO]}\circ\sigma^{-2}$
and $\one_{[O]}\circ R=1-\one_{[O]}$; hence $\hat g_{a,b}\circ R$ is cohomologous to
$b\one_{[OOO]}+a\one_{[CCC]}-t(a,b)\one_{[O]}$ plus a constant. By Proposition~\ref{prop:mirror}(a), $\Phi_{\hat g_{a,b}\circ R}=\Phi_{a,b}\circ\iota$
lies in $G$, so by uniqueness of the point of $G$ on each line, $-t(a,b)=t(b,a)$, and Proposition~\ref{prop:Gammasym}(a) gives
$\gamma(b,a)=-\gamma(a,b)$. Therefore $\gamma(a,b)=(a-b)F(a,b)$ with
$F(a,b):=\int_0^1\partial_1\gamma(b+s(a-b),b)\,ds$ real-analytic.

\emph{Second order.} Since $\Sw_*\mu_\kappa=\mu_{\bar\kappa}$ and $h_0=g_0\circ\Sw+\varpi$, we have
$\sigma^2_{\mu_\kappa}(h_0)=\sigma^2_{\mu_{\bar\kappa}}(g_0)$ and $\sigma^2_{\mu_{\bar\kappa}}(h_0)=\sigma^2_{\mu_\kappa}(g_0)$, so
$\varsigma(h_0)=-\varsigma(g_0)$. The polar forms $B_\mu(u,v):=\sum_{j\in\Z}\Cov_\mu(u,v\circ\sigma^j)$ satisfy
$B_{\mu_\kappa}(g_0,h_0)=B_{\mu_\kappa}(g_0,g_0\circ\Sw)=B_{\mu_{\bar\kappa}}(g_0\circ\Sw,g_0)=B_{\mu_{\bar\kappa}}(g_0,h_0)$, so the
cross term of $\varsigma$ vanishes and $\varsigma(ag_0+bh_0)=(a^2-b^2)\varsigma(g_0)$. By Lemma~\ref{lem:expansion},
$\gamma(a,b)=-\frac12\varsigma(g_0)(a-b)(a+b)+O(|(a,b)|^3)$. Comparing homogeneous parts of degree one and two of
$(a-b)F$ gives $F(0)=0$ and $F(a,b)=-\frac12\varsigma(g_0)(a+b)+O(|(a,b)|^2)$.

\emph{The curve.} Since $\nabla F(0)=-\frac12\varsigma(g_0)(1,1)\neq0$ (Proposition~\ref{prop:point}), the implicit function
theorem gives a neighbourhood $W$ of $0$ in which $\mathcal C:=\{F=0\}$ is a real-analytic curve through $0$ tangent to
$\{a+b=0\}$; shrinking $W$, $\mathcal C\cap\{a=b\}=\{0\}$. On $\mathcal C$, $\gamma=0$, which is (a) by Theorem~\ref{thm:C}.

\emph{No symmetry.} Let $(a,b)\in\mathcal C\setminus\{0\}$, so $a\neq b$, and write $t:=t(a,b)$. If $\hat g_{a,b}\circ R$
were cohomologous to $\hat g_{a,b}$ plus a constant, then $(b-a)\one_{[OOO]}+(a-b)\one_{[CCC]}-2t\one_{[O]}$ would be
cohomologous to a constant. The averages of $(\one_{[OOO]},\one_{[CCC]},\one_{[O]},1)$ along the periodic orbits of
$O^\infty$, $C^\infty$, $(OC)^\infty$, $(OOC)^\infty$ are $(1,0,1,1)$, $(0,1,0,1)$, $(0,0,\frac12,1)$, $(0,0,\frac23,1)$, which are
linearly independent; by the periodic criterion in (F3) this forces $a=b$, a contradiction. Since $\one_{[OOO]}\circ\Sw=\one_{[CCC]}$ and
$\one_{[O]}\circ\Sw=1-\one_{[O]}$, the same computation applies to $\hat g_{a,b}\circ\Sw$. Finally, $\Phi_{a,b}\circ\iota-\Phi_{a,b}
=\Phi_{\hat g_{a,b}\circ R-\hat g_{a,b}}$ is a coboundary on $\Sigma_D$ only if $\hat g_{a,b}\circ R-\hat g_{a,b}$ is one on
$\Sigma_2$ (compose with the section $s$ of the proof of Lemma~\ref{lem:type}).
\end{proof}

For $M=2$, the curve $\mathcal C$ extends numerically across the square $[-3,3]^2$, where it stays close to the
anti-diagonal.

We conclude with a summary of the possible relations between the two equilibrium states of a potential in $G$, with the
examples given above for each of them.

\begin{remark}\label{rmk:levels}
On $G$ the two equilibrium states are related as follows.
\begin{center}\small
\begin{tabular}{@{}>{\raggedright}p{3.3cm}>{\raggedright}p{3.5cm}>{\raggedright}p{5.2cm}l@{}}\toprule
locus in $G$ & examples & the two states are exchanged by & entropies\tabularnewline\midrule
mirror-symmetric potentials (Prop.~\ref{prop:mirror}(b)) & $T(S)$, Prop.~\ref{prop:order2}, Ex.~\ref{ex:doubling}(i),
Ex.~\ref{ex:labels} & $\iota$, a homeomorphism conjugating $\sigma$ with $\sigma^{-1}$ & equal\tabularnewline
$T(S_{\Sw})$ & Ex.~\ref{ex:doubling}(ii) & $\psi_\beta\circ\Sa\circ\phi_\alpha$, a Borel bijection & equal\tabularnewline
$G\setminus U=\{\Gamma=0\}\cap G$ & Prop.~\ref{prop:nosym} & an isomorphism (Theorem~\ref{thm:C}), in general not induced by
$\iota$ or $\Sw$ & equal\tabularnewline
$U$ (open, dense) & Prop.~\ref{prop:point}, Ex.~\ref{ex:witness} & none: not isomorphic & different\tabularnewline\bottomrule
\end{tabular}\end{center}
By Proposition~\ref{prop:swap}(c), the bijection in the second row does not come from a symmetry of $\Sigma_D$ covering
$\Sw$. By Proposition~\ref{prop:nosym}, the third row is strictly larger than the union of the first two, so $U$ cannot be
described as the complement of the symmetric potentials; this is why the proof of Theorem~\ref{thm:C} goes through
analyticity. The proof of Theorem~\ref{thm:C} only uses $\one_{[O]}$ and $\Phi_{\one_{[OOO]}}$, so the theorem holds in
every closed subspace of $\Bc$ containing them, such as $\Zc$ or $\Vc_n$ with $n\ge3$; it fails for type potentials of
order two, by Proposition~\ref{prop:order2}.
\end{remark}

\subsection*{Acknowledgements} We thank Godofredo Iommi for his fruitful comments and discussions.
S.~Ram\'irez was supported by ANID FONDECYT Postdoctorado 3240422.
Both authors thank IMERL for its financial support of research promotion activities.

\subsection*{Use of AI tools} The problem, its formulation in terms of equilibrium states and of the geometry of the set of potentials with more than one equilibrium state, and the strategies of the proofs are due to the authors, whose work on them began in 2025 without AI tools. From August 2026 we used Claude (Anthropic; Opus 5, 5.1; Fable 5.1, 5.2) to summarize our discussions, to carry out computations and complete proofs along lines we had set, to suggest generalizations of some statements, and to help draft and edit the text. The authors have checked all statements, proofs and references, and take full responsibility for the content of the paper.


\begin{thebibliography}{STYY}

\bibitem[Ati]{Ati} G.~Atkinson, Recurrence of co-cycles and random walks, J.\ London Math.\ Soc.\ (2) 13 (1976), 486--488.

\bibitem[Bow1]{Bow1} R.~Bowen, Some systems with unique equilibrium states, Math.\ Systems Theory 8 (1974/75), 193--202.

\bibitem[Bow2]{Bow2} R.~Bowen, \emph{Equilibrium States and the Ergodic Theory of Anosov Diffeomorphisms}, Lecture Notes in
Math.\ 470, Springer, 1975.

\bibitem[Cli]{Cli} V.~Climenhaga, Specification and towers in shift spaces, Comm.\ Math.\ Phys.\ 364 (2018), 441--504.

\bibitem[CR]{CR} D.~Coronel, J.~Rivera-Letelier, Phase diagram for intermittent maps, arXiv:2504.07864.

\bibitem[CT]{CT} V.~Climenhaga, D.~J.~Thompson, Beyond Bowen's specification property, in: \emph{Thermodynamic Formalism},
Lecture Notes in Math.\ 2290, Springer, 2021, 3--82.

\bibitem[FO]{FO} N.~A.~Friedman, D.~S.~Ornstein, On isomorphism of weak Bernoulli transformations, Adv.\ Math.\ 5 (1970),
365--394.

\bibitem[Kri]{Kri} W.~Krieger, On the uniqueness of the equilibrium state, Math.\ Systems Theory 8 (1974/75), 97--104.

\bibitem[KSW]{KSW} T.~Kucherenko, M.~Schmoll, C.~Wolf, Ergodic theory on coded shift spaces, Adv.\ Math.\ 457 (2024), 109913.

\bibitem[Lan]{Lan} S.~Lang, \emph{Fundamentals of Differential Geometry}, GTM 191, Springer, 1999.

\bibitem[Liv]{Liv} A.~N.~Liv\v sic, Cohomology of dynamical systems, Math.\ USSR Izv.\ 6 (1972), 1278--1301.

\bibitem[Mey1]{Mey1} T.~Meyerovitch, Tail invariant measures of the Dyck shift, Israel J.\ Math.\ 163 (2008), 61--83.

\bibitem[Mey2]{Mey2} T.~Meyerovitch, Gibbs and equilibrium measures for some families of subshifts, Ergodic Theory Dynam.\ Systems 33 (2013), 934--953.

\bibitem[Orn]{Orn} D.~S.~Ornstein, Bernoulli shifts with the same entropy are isomorphic, Adv.\ Math.\ 4 (1970), 337--352.

\bibitem[PP]{PP} W.~Parry, M.~Pollicott, Zeta functions and the periodic orbit structure of hyperbolic dynamics,
Ast\'erisque 187--188 (1990).

\bibitem[Rue]{Rue} D.~Ruelle, \emph{Thermodynamic Formalism}, 2nd ed., Cambridge University Press, 2004.

\bibitem[SaTY]{SaTY} Y.~Saiki, H.~Takahasi, J.~A.~Yorke, Piecewise linear maps with heterogeneous chaos, Nonlinearity 34 (2021),
5744--5761.

\bibitem[STYY]{STYY} Y.~Saiki, H.~Takahasi, K.~Yamamoto, J.~A.~Yorke, The dynamics of the heterochaos baker maps,
Chinese Ann.\ Math.\ Ser.\ B, to appear; arXiv:2401.00836.

\bibitem[Tak1]{Tak1} H.~Takahasi, Exponential mixing for heterochaos baker maps and the Dyck system, J.\ Dynam.\ Differential
Equations 37 (2025), 2409--2436.

\bibitem[Tak2]{Tak2} H.~Takahasi, Distributions of periodic points for the Dyck shift and the heterochaos baker maps,
Proc.\ Amer.\ Math.\ Soc.\ 154 (2026), 1057--1071.

\bibitem[Tak3]{Tak3} H.~Takahasi, Large deviation principles for periodic points of the Dyck shift, arXiv:2503.14164.

\bibitem[TY]{TY} H.~Takahasi, K.~Yamamoto, Heterochaos baker maps and the Dyck system: maximal entropy measures and a
mechanism for the breakdown of entropy approachability, Proc.\ Amer.\ Math.\ Soc.\ 153 (2025), 3335--3350.

\bibitem[Wal]{Wal} P.~Walters, \emph{An Introduction to Ergodic Theory}, GTM 79, Springer, 1982.

\end{thebibliography}
\end{document}